\documentclass[11pt]{article}
\usepackage[T1]{fontenc}
\usepackage{lmodern}
\usepackage{microtype}
\usepackage[margin=1in]{geometry}
\usepackage{authblk}
\usepackage{amsmath,amsthm,amsfonts,amssymb,mathtools}
\usepackage{enumitem,booktabs}
\setlist[enumerate,1]{label=\textup{(\roman*)},ref=\textup{(\roman*)}}
\usepackage{tikz}
\usepackage[hidelinks]{hyperref}

\definecolor{figureblue}{RGB}{0,72,158}
\definecolor{figureorange}{RGB}{204,85,0}
\tikzset{
  >=stealth,
  fig base/.style={font=\small},
  root vertex/.style={circle,fill=black,inner sep=1.4pt},
  digraph vertex/.style={circle,draw=black,line width=0.6pt,inner sep=1.5pt,minimum size=6mm},
  edge label/.style={fill=white,inner sep=1pt},
  primary edge/.style={line width=1.2pt,figureblue},
  secondary edge/.style={line width=0.75pt,black},
  accent edge/.style={line width=1.2pt,figureorange},
  primary dashed/.style={line width=1.2pt,densely dashed,figureblue},
  accent dashed/.style={line width=1.2pt,densely dashed,figureorange},
  primary arc/.style={->,primary edge},
  secondary arc/.style={->,secondary edge},
  region box/.style={draw=black,line width=0.75pt,dashed,rounded corners=8pt},
}

\newtheorem{theorem}{Theorem}[section]
\newtheorem{lemma}[theorem]{Lemma}
\newtheorem{corollary}[theorem]{Corollary}

\theoremstyle{definition}
\newtheorem{definition}[theorem]{Definition}
\newtheorem{remark}[theorem]{Remark}
\newtheorem{example}[theorem]{Example}
\theoremstyle{plain}

\numberwithin{equation}{section}

\newcommand{\R}{\mathbb R}
\newcommand{\Z}{\mathbb Z}

\title{\Large\bfseries Kernels in Line Multigraphs and Stable Matchings:\\
Hereditary Integrality and Total Dual Integrality\thanks{Supported in part by the
National Natural Science Foundation of China (No.\,12671377)
and the Shandong Provincial Natural Science Foundation (No.\,ZR2025MS104).}}
\author{Han Xiao\thanks{Corresponding author. Email: hxiao@ouc.edu.cn.}}
\affil{School of Mathematical Sciences\\Ocean University of China\\Qingdao, China}
\date{}

\begin{document}
\maketitle

\begin{abstract}
A kernel of a digraph is an independent and dominating set of vertices.
Kernels in oriented line multigraphs generalize stable matchings on their root graphs.
For clique-acyclic orientations of line multigraphs, we prove that the clique--domination system is totally dual integral (TDI) on every induced subdigraph if and only if it defines an integral polytope on every induced subdigraph.
Equivalently, the orientation is kernel perfect and contains no induced even-cycle obstruction.
From this result, we deduce that for stable matchings on multigraphs, the Rothblum system is TDI on every edge restriction if and only if it defines an integral polytope on every edge restriction, and obtain an analogous structural characterization.
In addition, we show that recognizing these hereditary properties in both models is coNP-complete.


\end{abstract}

\section{Introduction}

Stable matchings are independent edge sets without blocking edges in graphs with preferences, while kernels are independent and dominating vertex sets in digraphs.
These two concepts meet in line multigraphs.
Let $H$ be a loopless multigraph. Its line multigraph $L(H)$ has one vertex for each edge of $H$ and one edge for each common endpoint of two distinct edges of $H$.
Strict preferences at the vertices of $H$ induce an orientation $D_\prec$ of $L(H)$ by directing each line edge toward the edge preferred at the corresponding endpoint.
The kernels of $D_\prec$ are precisely the stable matchings of $(H,\prec)$, since independence expresses the matching condition and domination expresses stability.
General orientations of $L(H)$ need not arise from endpoint preferences.

We study integrality and total dual integrality (TDI) under induced vertex restrictions for kernels and under edge restrictions for stable matchings.
For a digraph $D=(V,A)$, let $N_D^+[v]$ denote the closed out-neighborhood of $v$ and write $x(U)=\sum_{u\in U}x_u$ for $x\in\R^V$ and $U\subseteq V$.
The \emph{clique--domination system} $\sigma(D)$ consists of nonnegativity constraints $x_v\ge 0$, domination constraints $x(N_D^+[v])\ge 1$ for all $v\in V$, and clique constraints $x(Q)\le 1$ for all cliques $Q$ of $D$.
We say that $D$ is \emph{kernel ideal} (KI) if $\sigma(D')$ defines the convex hull of kernel incidence vectors on every induced subdigraph $D'$ of $D$, and \emph{kernel Mengerian} (KM) if $\sigma(D')$ is TDI on every induced subdigraph $D'$.
For a preference system $(H,\prec)$, the \emph{Rothblum system} $\pi(H,\prec)$ keeps the nonnegativity and domination constraints of $\sigma(D_\prec)$ and replaces its clique constraints with the star constraints $x(\delta_H(u))\le 1$ for all $u\in V(H)$, where $\delta_H(u)$ is the set of edges incident with $u$.
For $F\subseteq E(H)$, let $H_F=(V(H),F)$ and restrict the preferences to $\prec_F$ on $H_F$.
We call $(H,\prec)$ \emph{stable-matching ideal} (SMI) if $\pi(H_F,\prec_F)$ defines an integral polytope for every $F$, and \emph{stable-matching Mengerian} (SMM) if it is TDI for every $F$.
Under the identification $V(D_\prec)=E(H)$, edge restrictions correspond precisely to induced subdigraphs, since $D_{\prec_F}=D_\prec[F]$ for every $F\subseteq E(H)$.

We focus on orientations satisfying \emph{clique-acyclicity} (CA): the irreversible arcs (those lacking a reverse arc) inside every clique form an acyclic digraph.
Equivalently, every induced subdigraph has a nonempty fractional kernel polytope (Lemma~\ref{lem:fk-nonempty}).
Digons between parallel root edges remain permissible.
For a preference system $(H,\prec)$, the orientation $D_\prec$ is CA if and only if $(H,\prec)$ contains no cyclic preference triangle (Lemma~\ref{lem:preference-ca}).
On a simple root, CA makes each clique induced by a star a transitive tournament and thus yields endpoint preferences.
On a multigraph, compatibility across such cliques can fail even under CA (Example~\ref{ex:mixed-obstruction}).
As shown in Section~\ref{sec:stable-consequences}, $D_\prec$ is CA exactly when $\sigma(D_\prec[F])$ and $\pi(H_F,\prec_F)$ define the same polytope for every $F\subseteq E(H)$.
Under CA, for each $F$, one system is TDI if and only if the other is.

\paragraph{Main results.}
Our first theorem characterizes both hereditary properties for CA orientations of line multigraphs (Theorem~\ref{thm:general-characterization}):
\begin{quote}
\emph{A clique-acyclic orientation $D$ of a line multigraph is kernel ideal if and only if it is kernel Mengerian, if and only if $D$ is kernel perfect and contains no induced even-cycle obstruction.}
\end{quote}
Here \emph{kernel perfectness} requires every induced subdigraph to admit a kernel; under CA, Borodin, Kostochka, and Woodall~\cite{BoroKost98} characterized this property by requiring every directed odd cycle to have a chord or a pseudochord (Theorem~\ref{thm:bkw}).
To capture the additional obstruction to integrality, consider a vertex set $S$ such that $D[S]$ is a disjoint union of digons and chordless directed cycles without pseudochords.
We form an undirected auxiliary graph $B_D(S)$ on $S$ by joining consecutive vertices along each cycle or digon of $D[S]$, and joining the two out-neighbors in $S$ of each outside vertex that has exactly two out-neighbors in $S$.
Theorem~\ref{thm:general-characterization} shows that $D$ is kernel ideal (and kernel Mengerian) if and only if $B_D(S)$ is bipartite for every such packing $S$.
When $D$ is kernel perfect, every cycle in $S$ is even, and any nonbipartite component of $B_D(S)$ yields an \emph{even-cycle obstruction}.

Second, in Section~\ref{sec:stable-consequences}, we apply this characterization to stable matchings in preference systems on multigraphs.
On the three-edge restriction of a cyclic preference triangle, the Rothblum system has the unique feasible point $(1/2,1/2,1/2)$.
Consequently, every SMI or SMM preference system induces a CA orientation.
Theorem~\ref{thm:stable-hereditary} therefore requires no CA hypothesis. It characterizes both SMI and SMM by the absence of cyclic preference triangles and the bipartiteness of the analogous auxiliary graph $B_\prec(S)$ for every preference-cycle packing $S$.
For each $S$, bipartiteness means that $S$ partitions into two stable matchings on the restriction to $S$ and the outside edges having exactly two dominators in $S$.
In particular, on every bipartite multigraph with arbitrary strict endpoint preferences, the Rothblum system defines an integral polytope and is TDI (Corollary~\ref{cor:stable-bipartite}).

Third, we establish the computational complexity of recognizing these hereditary properties in Section~\ref{sec:recognition}.
Both characterizations provide polynomially verifiable negative certificates, placing recognition in coNP.
By a single reduction from the directed two-disjoint-paths problem, Theorem~\ref{thm:recognition-complexity} shows that recognizing SMI or SMM preference systems and recognizing kernel ideal or kernel Mengerian CA orientations are coNP-complete, even on simple triangle-free roots where every restriction admits a stable matching or a kernel.
Corollary~\ref{cor:recognition-general} further shows that recognizing KI and KM remains coNP-complete for orientations of line multigraphs without assuming clique-acyclicity.

\paragraph{Related work.}
For general digraphs, Chen, Chen, and Zang~\cite{ChenChenZang16} characterized kernel ideal and kernel Mengerian digraphs under the \emph{pairwise} stability formulation, which retains only the clique capacities for singletons and adjacent pairs.
Even on line graphs of simple bipartite graphs, the pairwise and clique systems can have different fractional polytopes (Example~\ref{ex:proper-odd-cycle}).
Within CA orientations of line multigraphs, Theorem~\ref{thm:general-characterization} resolves Problems~1.4 and~1.5 of~\cite{ChenChenZang16} and gives a partial answer to the kernel-hull questions on EGRES Open~\cite{EgresKernelPolytope,EgresStable}.
Because a CA orientation of a line multigraph need not admit a preference realization, Theorem~\ref{thm:general-characterization} cannot be deduced directly from known results on stable matchings.

For stable matchings on simple bipartite graphs, Rothblum~\cite{Roth92} proved integrality of $\pi(H,\prec)$ (see K\"onemann, Pashkovich, and Toth~\cite{KoenPashToth16} for an elementary proof), and Kir\'aly and Pap~\cite{KiraPap08} proved TDI (which, combined with Barbato and Lancini~\cite{BarbLanc26}, yields box-TDI).
On general simple graphs, Abeledo and Rothblum~\cite{AbeRoth94} proved that every extreme point of the fractional stable-matching polytope is half-integral and characterized extreme points via odd cycles in an associated subgraph.
Chen, Ding, Hu, and Zang~\cite{ChenDing12} characterized integrality and TDI for a given preference system on a simple graph.
Kavitha~\cite{Kavitha26} used the stable matching polytope of an auxiliary bipartite multigraph, in which parallel copies are ranked in opposite orders at their endpoints, to obtain a compact extended formulation for the popular max-critical matching polytope.
Theorem~\ref{thm:stable-hereditary} and Corollary~\ref{cor:stable-bipartite} allow arbitrary strict orders on parallel copies.

\paragraph{Organization.}
Section~\ref{sec:preliminaries} introduces both models, establishes basic properties of CA, and gives a TDI-preserving reduction lemma.
Section~\ref{sec:kernel} characterizes CA orientations that are KI and KM (Theorem~\ref{thm:general-characterization}).
Section~\ref{sec:stable-consequences} applies this result to characterize preference systems that are SMI and SMM.
Section~\ref{sec:recognition} proves that recognizing KI, KM, SMI, and SMM is coNP-complete.

\section{Preliminaries}
\label{sec:preliminaries}

Throughout, all graphs and digraphs are finite and loopless, and both root graphs and line graphs may be multigraphs.
For a root multigraph $H$, we write $e=uv$ when $e\in E(H)$ has endpoints $u$ and $v$.
The \emph{star} at a vertex $u\in V(H)$ is the set $\delta_H(u)$ of edges incident with $u$.
For a vector $x$ and a subset $U$ of its index set, write $x(U)=\sum_{i\in U}x_i$.
Denote by $\chi_U$ the incidence vector of $U$, and write $\chi_i$ for $\chi_{\{i\}}$.

A polytope is \emph{integral} if all of its vertices are integral; we regard the empty polytope as integral and adopt the convention $\operatorname{conv}(\varnothing)=\varnothing$.
A vector $x$ is \emph{half-integral} if $2x$ is integral.
A rational linear system $Ax\le b$ is \emph{totally dual integral (TDI)} if, for every integral vector $w$ such that $\max\{w^Tx:Ax\le b\}$ is finite, the dual linear program admits an integral optimal solution.
By the Edmonds--Giles theorem~\cite{EdmoGile84}, a TDI system with integral right-hand side defines an integral polyhedron.

\subsection{Stable matchings and kernels}
\label{sec:models}

A \emph{preference system} $(H,\prec)$ assigns a strict linear order $\prec_u$ to $\delta_H(u)$ at each $u\in V(H)$, where $f\prec_u e$ means that $u$ prefers $f$ to $e$.
For $e\in E(H)$, define its set of \emph{dominators} by
\[
 \varphi_\prec(e)=\{e\}\cup
 \{f\in E(H): f\prec_u e\text{ at a common endpoint }u\}.
\]
Because $\varphi_\prec(e)$ is a set union, a parallel edge preferred to $e$ at both endpoints is counted once.
A \emph{matching} $M$ is a set of pairwise vertex-disjoint edges.
An edge $e\notin M$ is a \emph{blocking edge} for $M$ if $M\cap\varphi_\prec(e)=\varnothing$.
A matching $M$ is \emph{stable} if it has no blocking edge, or equivalently, if $M\cap\varphi_\prec(e)\ne\varnothing$ for every $e\in E(H)$.
The \emph{Rothblum system} of $(H,\prec)$ is
\begin{equation}\label{eq:rothblum}
 \pi(H,\prec):\quad
 \begin{array}{ll}
 x_e\ge 0 & \forall e\in E(H),\\
 x(\varphi_\prec(e))\ge 1 & \forall e\in E(H),\\
 x(\delta_H(u))\le 1 & \forall u\in V(H).
 \end{array}
\end{equation}
Let $FSM(H,\prec)=\{x\in\R^{E(H)}:x\text{ satisfies }\pi(H,\prec)\}$ be the \emph{fractional stable-matching polytope}.
Its integral points are precisely the incidence vectors of stable matchings of $(H,\prec)$, so $FSM(H,\prec)$ is integral if and only if it is the convex hull of these vectors.
For $F\subseteq E(H)$, write $H_F=(V(H),F)$ and let $\prec_F$ denote the restriction of each $\prec_u$ to $\delta_{H_F}(u)$.

\begin{definition}\label{def:stable-properties}
A preference system $(H,\prec)$ is \emph{stable-matching ideal (SMI)} if $FSM(H_F,\prec_F)$ is integral for every $F\subseteq E(H)$, and \emph{stable-matching Mengerian (SMM)} if $\pi(H_F,\prec_F)$ is TDI for every $F\subseteq E(H)$.
\end{definition}

By the Edmonds--Giles theorem, every SMM preference system is SMI.

For kernels in digraphs, let $D=(V,A)$ be a loopless digraph.
Write $u\to v$ when $D$ has at least one arc from $u$ to $v$.
A \emph{digon} is a pair of opposite arcs $u\to v$ and $v\to u$ between the same two vertices.
In the underlying undirected graph, an \emph{independent set} has no pair of adjacent vertices, whereas a \emph{clique} is a set of pairwise adjacent vertices; write $\mathcal C(D)$ for the family of all nonempty cliques of $D$, including singletons.
A set $K\subseteq V$ \emph{dominates} $v\in V$ if $v\in K$ or $v\to u$ for some $u\in K$, and $K$ is a \emph{kernel} if it is independent and dominates every vertex of $D$.
Set $N_D^+(v)=\{u\in V:v\to u\text{ in }D\}$ and $N_D^+[v]=\{v\}\cup N_D^+(v)$, omitting the subscript $D$ when clear.
The \emph{clique--domination system} of $D$ is
\begin{equation}\label{eq:sigma}
 \sigma(D):\quad
 \begin{array}{ll}
 x_v\ge 0 & \forall v\in V,\\
 x(N_D^+[v])\ge 1 & \forall v\in V,\\
 x(Q)\le 1 & \forall Q\in\mathcal C(D).
 \end{array}
\end{equation}
Its feasible set is the \emph{fractional kernel polytope} $FK(D)=\{x\in\R^V:x\text{ satisfies }\sigma(D)\}$, and $K(D)$ denotes the convex hull of kernel incidence vectors of $D$.
Again, the integral points of $FK(D)$ are precisely the kernel incidence vectors.
For $w\in\R^V$, the dual of maximizing $w^Tx$ over $FK(D)$ is
\begin{equation}\label{eq:kernel-dual}
 \begin{array}{rl}
 \displaystyle\min &
 \displaystyle\sum_{Q\in\mathcal C(D)}\beta_Q-\sum_{v\in V}\alpha_v\\[2pt]
 \text{subject to} &
 \displaystyle\sum_{Q\ni u}\beta_Q
 -\sum_{v:\,u\in N_D^+[v]}\alpha_v-\gamma_u=w_u
 \qquad\forall u\in V,\\[2pt]
 &\alpha,\beta,\gamma\ge 0,
 \end{array}
\end{equation}
where $\alpha$, $\beta$, and $\gamma$ are the dual variables for domination, clique capacity, and nonnegativity, respectively.
Thus $\sigma(D)$ is TDI if and only if~\eqref{eq:kernel-dual} admits an integral optimal solution whenever $w\in\Z^V$ yields a finite primal optimum.

\begin{definition}\label{def:km}
A digraph $D$ is \emph{kernel ideal (KI)} if $FK(D')=K(D')$ for every induced subdigraph $D'$ of $D$, \emph{kernel Mengerian (KM)} if $\sigma(D')$ is TDI for every induced subdigraph $D'$, and \emph{kernel perfect} if every induced subdigraph $D'$ has a kernel.
\end{definition}

Every KM digraph is KI.
Both terms here refer to the clique--domination system~\eqref{eq:sigma}.
The pairwise system of~\cite{ChenChenZang16} omits the capacities of cliques of size at least three, retaining $x_u+x_v\le 1$ for adjacent pairs and $x_v\le 1$ for all vertices, including isolated ones.
An orientation is \emph{induced-minimal nonideal} if it is not KI while every proper induced subdigraph is KI.

\subsection{Line multigraphs and clique-acyclicity}
\label{sec:line-ca}

The \emph{line multigraph} $L(H)$ of a root multigraph $H$ has vertex set $E(H)$, with one edge joining distinct $e,f\in E(H)$ for each common endpoint of $e$ and $f$ in $H$.
An \emph{orientation} $D$ of $L(H)$ assigns exactly one direction to each line edge. We identify $V(D)$ with $E(H)$.
Thus a digon can occur only between parallel root edges.
For every $F\subseteq V(D)$, the induced subdigraph $D[F]$ is an orientation of $L(H_F)$, where $H_F=(V(H),F)$ is obtained by deleting edges of $H$ and keeping all root vertices.
For $z\in V(D)$, we write $D-z=D[V(D)\setminus\{z\}]$.

Given a preference system $(H,\prec)$, orient each line edge corresponding to a common endpoint $u$ from $e$ to $f$ whenever $f\prec_u e$, and denote the resulting orientation by $D_\prec$.
Then $N_{D_\prec}^+[e]=\varphi_\prec(e)$ for all $e\in E(H)$, and $D_\prec[F]=D_{\prec_F}$ for every $F\subseteq E(H)$, so the kernels of $D_\prec[F]$ are precisely the stable matchings of $(H_F,\prec_F)$.
In particular, opposite orders at the endpoints of a parallel pair induce a digon.
Conversely, a \emph{preference realization} of an orientation $D$ of $L(H)$ is a choice of strict endpoint orders whose induced orientation agrees with $D$ in directed adjacencies and arc multiplicities.

A \emph{cyclic preference triangle} in $(H,\prec)$ consists of three edges $e=uv$, $f=vw$, and $g=wu$ on distinct root vertices $u,v,w$, labeled so that
\[
 f\prec_v e,\qquad g\prec_w f,\qquad e\prec_u g.
\]
In any digraph $D$, an arc $u\to v$ is \emph{irreversible} if $v\to u$ is absent, and a directed cycle is \emph{proper} if all of its arcs are irreversible.
We call $D$ \emph{clique-acyclic (CA)} if the irreversible arcs within every clique of $D$ form an acyclic digraph.
Equivalently, every nonempty clique $Q$ contains a vertex $v$ with no outgoing irreversible arc in $D[Q]$.
Such a vertex receives an arc from every other vertex of $Q$, so $\{v\}$ is a kernel of $D[Q]$.

\begin{lemma}\label{lem:preference-ca}
For a preference system $(H,\prec)$, the orientation $D_\prec$ is clique-acyclic if and only if $(H,\prec)$ contains no cyclic preference triangle.
\end{lemma}
\begin{proof}
A cyclic preference triangle induces an irreversible directed triangle, which is a clique.
Conversely, every irreversible arc within a root star follows its strict preference order, so no irreversible cycle can lie in a single star.
Suppose a clique of $D_\prec$ contains an irreversible cycle, and choose a shortest such cycle $e_1\to e_2\to\cdots\to e_k\to e_1$; since irreversible arcs cannot form a digon, $k\ge 3$.
Every nonconsecutive pair on this cycle is adjacent in the clique; an irreversible arc between two nonconsecutive vertices would produce a shorter irreversible cycle, so every nonconsecutive pair must form a digon of parallel root edges.
If $k\ge 5$, the nonconsecutive pairs connect all indices $\{1,\ldots,k\}$, forcing all $e_i$ to be mutually parallel and hence to lie in one star.
If $k=4$, then $e_1,e_2$ share a root vertex $u$, and since $e_3$ is parallel to $e_1$ and $e_4$ is parallel to $e_2$, all four edges lie in $\delta_H(u)$.
Both cases contradict the acyclicity of irreversible arcs in a star.
Thus $k=3$.
Three pairwise adjacent root edges either share a common vertex (ruled out as above) or form a root triangle, which must be a cyclic preference triangle.
\end{proof}

In particular, every preference system on a bipartite root induces a CA orientation.
If $H$ is simple and $D$ is CA, each nonempty star $\delta_H(u)$ induces a transitive tournament in $D$, so the resulting orders give a preference realization.
On multigraphs, however, CA does not guarantee preference realizability (Example~\ref{ex:mixed-obstruction}).

On the restriction to the three edges $F=\{e,f,g\}$ of a cyclic preference triangle, the Rothblum star and domination inequalities force $x_e+x_f=x_f+x_g=x_g+x_e=1$.
The unique feasible point $(1/2,1/2,1/2)$ of $\pi(H_F,\prec_F)$ is fractional and violates the clique constraint $x_e+x_f+x_g\le 1$ of $\sigma(D_\prec[F])$.
Consequently, every SMI or SMM preference system is free of cyclic preference triangles, and hence induces a CA orientation by Lemma~\ref{lem:preference-ca}.

In the kernel setting, CA is precisely hereditary feasibility of the fractional kernel polytope.

\begin{lemma}\label{lem:fk-nonempty}
An orientation $D$ of a line multigraph is clique-acyclic if and only if $FK(D[U])$ is nonempty for every $U\subseteq V(D)$.
\end{lemma}
\begin{proof}
Suppose $D$ is CA.
Since CA is hereditary, every nonempty induced subdigraph $J=D[U]$ is CA.
Reverse all arcs of $J$ and suppress duplicate arcs. This preserves CA and turns each $N_J^+[v]$ into the closed in-neighborhood of $v$.
The fractional kernel theorem of Aharoni and Holzman~\cite{AharHolz98} applied to the resulting digraph gives a nonnegative vector $x$ satisfying all clique inequalities.
Moreover, for each $v\in V(J)$, some clique $Q\subseteq N_J^+[v]$ has $x(Q)=1$.
Hence $x(N_J^+[v])\ge 1$ for all $v$, so $x\in FK(J)$.
The empty restriction has the unique zero-dimensional feasible point.

Conversely, suppose a clique contains an irreversible cycle $v_1\to\cdots\to v_k\to v_1$ ($k\ge 3$).
Put $U=\{v_1,\ldots,v_k\}$ and $J=D[U]$.
For any $x\in FK(J)$, the clique inequality gives $x(U)\le 1$, and because $v_{i+1}\not\to v_i$ (indices modulo $k$), domination at $v_{i+1}$ gives
\[
 1\le x(N_J^+[v_{i+1}])\le x(U)-x_{v_i}\le 1-x_{v_i}.
\]
Nonnegativity forces $x_{v_i}=0$ for every $i$, contradicting domination.
Thus $FK(J)=\varnothing$.
\end{proof}

\begin{corollary}\label{cor:ki-ca-kernel-perfect}
A kernel ideal orientation of a line multigraph is clique-acyclic if and only if it is kernel perfect.
\end{corollary}
\begin{proof}
If $D$ is CA and KI, then every $FK(D[U])$ is nonempty by Lemma~\ref{lem:fk-nonempty} and integral by KI, so it contains a kernel incidence vector.
Conversely, kernel perfectness gives a kernel incidence vector in $FK(D[U])$ for every $U\subseteq V(D)$, whence $D$ is CA by Lemma~\ref{lem:fk-nonempty}.
\end{proof}

The directed triangle $a\to b\to c\to a$ has no kernel. Its fractional kernel polytope is empty, and the fractional kernel polytope of each proper induced subdigraph consists of a single integral point. Thus the triangle is KI under our convention.
To state the characterization of kernel perfectness, recall that a \emph{chord} of a directed cycle joins two nonconsecutive vertices in either direction, while a \emph{pseudochord} reverses one of its cycle arcs.

\begin{theorem}[Borodin, Kostochka, and Woodall~\cite{BoroKost98}]
\label{thm:bkw}
An orientation $D$ of $L(H)$ is kernel perfect if and only if $D$ is clique-acyclic and every directed odd cycle in $D$ has a chord or a pseudochord.
Equivalently, $D$ is clique-acyclic and there is no odd cycle $C$ in $H$ for which $D[E(C)]$ is a directed cycle.
\end{theorem}

In particular, every CA orientation of the line multigraph of a bipartite root is kernel perfect.

\begin{remark}\label{rem:clique-family}
A pairwise-intersecting family of two-element sets either shares a common element or lies in a three-element set.
Consequently, every clique of $L(H)$ is contained in a star $\delta_H(u)$ or in the set $E(H[\{u,v,w\}])$ of all edges on three distinct root vertices, including all parallel copies.
Each nonempty set of either type is itself a clique.
Together with nonnegativity, the capacity inequalities for these polynomially many sets imply all clique inequalities.
\end{remark}

Theorem~\ref{thm:bkw} concerns kernel perfectness and permits proper directed odd cycles with chords.
The next example uses such a cycle to show how clique inequalities strengthen the pairwise formulation of~\cite{ChenChenZang16} even for a simple bipartite root.

\begin{example}[Clique versus pairwise formulations]\label{ex:proper-odd-cycle}
Let $H$ be the simple bipartite graph with edges $a=uv$, $b=vx$, $c=xy$, $d=yu$, and $w=us$, and let $D$ be the orientation of $L(H)$ given by $a\to b\to c\to d\to a$ and $d\to w\to a$.
Each nonempty star induces a transitive tournament in $D$, so $D$ admits a preference realization.
On every edge restriction the root remains bipartite, and every clique lies in a star by Remark~\ref{rem:clique-family}.
Thus the clique and star capacities are equivalent in the presence of nonnegativity, and Rothblum's theorem~\cite{Roth92} gives KI for~\eqref{eq:sigma}.
The all-$1/2$ vector satisfies the singleton and pair capacities. It also satisfies domination because the proper directed odd cycle $a\to b\to c\to d\to w\to a$ (with chord $d\to a$) gives every vertex an out-neighbor.
This vector violates $x_a+x_d+x_w\le 1$, a clique inequality valid for every kernel. Hence it lies outside $K(D)$, and the pairwise polytope is nonintegral.
\end{example}

\subsection{TDI-preserving projection of zero coordinates}
\label{sec:tdi-tools}

If $x_z=0$ throughout $FK(D)$, projecting out $x_z$ retains the inequality $x(N_D^+(z))\ge 1$.
Deleting $z$ from $D$ drops this domination row, which may still constrain the remaining variables.
Section~\ref{sec:kernel} therefore requires a TDI criterion for projection with all rows retained.

An inequality is \emph{tight} at a point if it holds with equality there, and \emph{globally tight} if equality holds throughout the polyhedron.
The following lemma isolates the integer adjustment used in~\cite[Lemma~3.3]{ChenDing12}.

\begin{lemma}\label{lem:zero-lift}
Let $A,B$ be integral matrices and $b$ a rational vector such that
\[
 P=\{(x,z):Ax+Bz\le b,\ x,z\ge 0\}\ne\varnothing,
\]
and suppose $z=0$ for every $(x,z)\in P$.
Then this system is TDI if and only if the projected system $Ax\le b,\ x\ge 0$ (retaining every original row) is TDI.
\end{lemma}
\begin{proof}
Put $Q=\{x:Ax\le b,\ x\ge 0\}$, so that $P=\{(x,0):x\in Q\}$.
Suppose first that the full system is TDI.
For any integral objective $w$ with a finite optimum over $Q$, extend it to $(w,0)$ over $P$ and take an integral optimal dual solution.
Deleting the $z$-columns from the selected rows (dropping the trivial $0\le 0$ rows arising from $z\ge 0$) produces an integral optimal dual for $w$ in $Ax\le b,\ x\ge 0$ with the same objective value.

Conversely, suppose the all-row system on $Q$ is TDI.
For each coordinate $z_j$, since $\max_P z_j=0$ and the system has rational data, linear programming duality expresses $z_j\le 0$ as a nonnegative rational combination of the original inequalities (including nonnegativity) whose right-hand sides sum to $0$.
Clearing denominators gives a nonnegative integer combination equal to $k_j z_j\le 0$ for some integer $k_j\ge 1$; adding $k_j-1$ copies of the original nonnegativity row $-z_j\le 0$ yields a nonnegative integer combination of original rows equal to $z_j\le 0$ with total right-hand side $0$.

Now let $(w,\eta)$ be any integral objective with a finite optimum on $P$.
Since $z=0$ on $P$, the objective $w$ has the same finite optimum on $Q$; choose an integral optimal dual for $w$ in $Ax\le b,\ x\ge 0$.
Restoring the $z$-columns in the selected rows gives a nonnegative integer combination of original rows whose $x$-coefficients equal $w$, whose $z$-coefficients are integral (as $B$ is integral), and whose objective value equals $\max_P(w^Tx+\eta^Tz)$.
Adding suitable nonnegative integer multiples of the zero-cost representations of $z_j\le 0$ and of the nonnegativity rows $-z_j\le 0$ adjusts every $z$-coefficient to $\eta_j$ without changing the $x$-coefficients or the dual objective value.
\end{proof}

\section{Kernel ideal and Mengerian orientations}
\label{sec:kernel}

Throughout this section, $D$ is a clique-acyclic orientation of a line multigraph.
We use $e,f,z$ for vertices of $D$.

\subsection{Structural characterization}
\label{sec:configurations}

An \emph{induced directed-cycle packing} in $D$ is a vertex set $S\subseteq V(D)$ (possibly empty) such that every connected component of the underlying undirected graph of $D[S]$ induces either a directed cycle (with no chords or pseudochords) or a digon, with no arcs joining distinct components.
Under CA, induced directed triangles cannot occur.

For an induced directed-cycle packing $S\subseteq V(D)$, define the set of outside vertices having exactly two out-neighbors in $S$ by
\[
 T_D(S)=\{z\in V(D)\setminus S:|N_D^+(z)\cap S|=2\}.
\]
For $T\subseteq T_D(S)$, let $B_D(S,T)$ be the simple undirected \emph{auxiliary graph} on vertex set $S$ obtained by joining consecutive vertices along each directed cycle of $D[S]$ (so each digon component gives a single edge) and joining the two vertices of $N_D^+(z)\cap S$ for each $z\in T$, suppressing parallel edges.
Write $B_D(S)=B_D(S,T_D(S))$.

Each edge of $B_D(S,T)$ corresponds to an alternation constraint.
If $S$ is partitioned into two kernels of $D[S\cup T]$, consecutive vertices on each cycle must lie in opposite classes by independence.
The two out-neighbors in $S$ of each $z\in T$ must also lie in opposite classes so that both kernels dominate $z$.

\begin{definition}\label{def:cycle-obstruction}
Let $S\subseteq V(D)$ be a nonempty induced directed-cycle packing such that every cycle of $D[S]$ is even, and let $T\subseteq T_D(S)$.
The pair $(S,T)$ is an \emph{even-cycle obstruction} if every connected component of $B_D(S,T)$ is nonbipartite.
The corresponding obstruction is the induced subdigraph $D[S\cup T]$ (retaining all induced arcs, including arcs within $T$).
\end{definition}

When every cycle of $D[S]$ is even, a single nonbipartite connected component $W$ of $B_D(S,T)$ yields an even-cycle obstruction $(S_0,T_0)$ by taking $S_0=V(W)$ (which is a union of cycle components of $D[S]$) and letting $T_0\subseteq T$ consist of the vertices whose two out-neighbors in $S$ belong to $S_0$.
The cycle edges on $S_0$ and the pairs contributed by $T_0$ are precisely the edges of $W$, so $B_D(S_0,T_0)=W$.

\begin{theorem}\label{thm:general-characterization}
Let $D$ be a clique-acyclic orientation of a line multigraph.
The following are equivalent:
\begin{enumerate}
\item\label{item:gen-ki} $D$ is kernel ideal;
\item\label{item:gen-km} $D$ is kernel Mengerian;
\item\label{item:gen-bip} $B_D(S)$ is bipartite for every induced directed-cycle packing $S\subseteq V(D)$;
\item\label{item:gen-obs} $D$ is kernel perfect and contains no induced even-cycle obstruction.
\end{enumerate}
\end{theorem}

When these equivalent conditions hold, for every integral weight vector $w$, the maximum weight of a kernel of $D$ equals the minimum value of an integral solution to~\eqref{eq:kernel-dual}.
Moreover, condition~\ref{item:gen-bip} means precisely that every induced directed-cycle packing $S$ can be partitioned into two kernels of $D[S\cup T_D(S)]$.
Indeed, each color class of a proper $2$-coloring of $B_D(S)$ is independent, dominates $S$ along the cycles, and dominates $T_D(S)$ by the alternation constraints.
Conversely, any two kernels partitioning $S$ must respect all these constraints. For $S=\varnothing$ both kernels are empty.

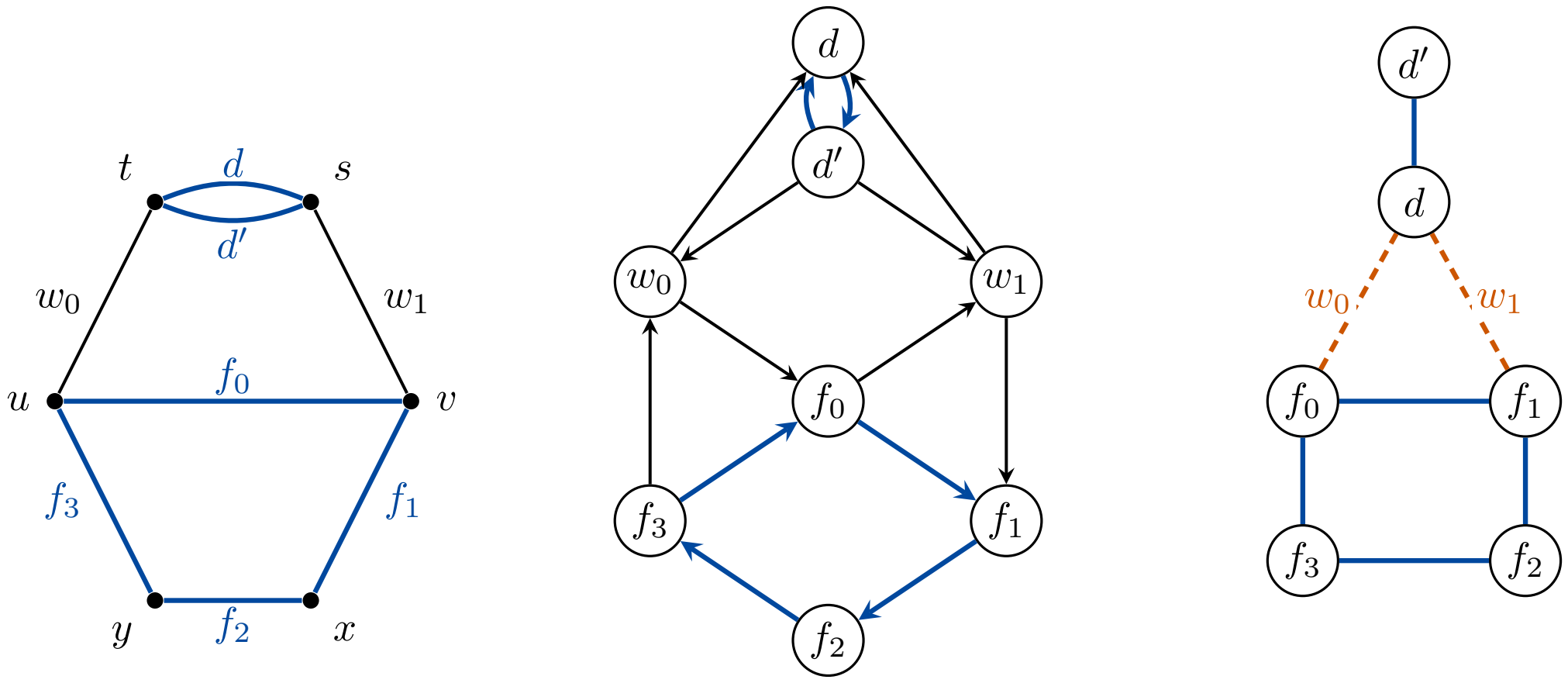
\begin{figure}[!ht]
\centering
\begin{tikzpicture}[fig base,x=0.95cm,y=0.85cm]
\begin{scope}[xshift=-6.6cm]
\node[root vertex,label=left:$u$] (u) at (0,0) {};
\node[root vertex,label=right:$v$] (v) at (3.2,0) {};
\node[root vertex,label=above left:$t$] (t) at (0.9,2) {};
\node[root vertex,label=above right:$s$] (s) at (2.3,2) {};
\node[root vertex,label=below left:$y$] (y) at (0.9,-2) {};
\node[root vertex,label=below right:$x$] (x) at (2.3,-2) {};
\draw[primary edge] (u) -- node[above,edge label] {$f_0$} (v);
\draw[primary edge] (x) -- node[right=4pt,edge label] {$f_1$} (v);
\draw[primary edge] (y) -- node[below,edge label] {$f_2$} (x);
\draw[primary edge] (u) -- node[left=4pt,edge label] {$f_3$} (y);
\draw[secondary edge] (u) -- node[left=4pt,edge label] {$w_0$} (t);
\draw[secondary edge] (s) -- node[right=4pt,edge label] {$w_1$} (v);
\draw[primary edge] (t) to[bend left=22] node[above,edge label] {$d$} (s);
\draw[primary edge] (t) to[bend right=22] node[below,edge label] {$d'$} (s);
\node at (1.6,-3.2) {(a) Root multigraph $H$};
\end{scope}
\begin{scope}
\node[digraph vertex] (f0) at (0,0) {$f_0$};
\node[digraph vertex] (f1) at (1.6,-1.2) {$f_1$};
\node[digraph vertex] (f2) at (0,-2.4) {$f_2$};
\node[digraph vertex] (f3) at (-1.6,-1.2) {$f_3$};
\node[digraph vertex] (w0) at (-1.6,1.2) {$w_0$};
\node[digraph vertex] (w1) at (1.6,1.2) {$w_1$};
\node[digraph vertex] (dp) at (0,2.4) {$d'$};
\node[digraph vertex] (d) at (0,3.6) {$d$};
\draw[primary arc] (f0) -- (f1);
\draw[primary arc] (f1) -- (f2);
\draw[primary arc] (f2) -- (f3);
\draw[primary arc] (f3) -- (f0);
\draw[primary arc] (d) to[bend left=24] (dp);
\draw[primary arc] (dp) to[bend left=24] (d);
\draw[secondary arc] (f3) -- (w0);
\draw[secondary arc] (w0) -- (f0);
\draw[secondary arc] (f0) -- (w1);
\draw[secondary arc] (w1) -- (f1);
\draw[secondary arc] (dp) -- (w0);
\draw[secondary arc] (dp) -- (w1);
\draw[secondary arc] (w0) -- (d);
\draw[secondary arc] (w1) -- (d);
\node at (0,-3.2) {(b) Oriented line multigraph $D$};
\end{scope}
\begin{scope}[xshift=5.0cm]
\node[digraph vertex] (f0) at (-1,0) {$f_0$};
\node[digraph vertex] (f1) at (1,0) {$f_1$};
\node[digraph vertex] (f2) at (1,-1.6) {$f_2$};
\node[digraph vertex] (f3) at (-1,-1.6) {$f_3$};
\node[digraph vertex] (d) at (0,2) {$d$};
\node[digraph vertex] (dp) at (0,3.4) {$d'$};
\draw[primary edge] (f0) -- (f1) -- (f2) -- (f3) -- (f0);
\draw[primary edge] (d) -- (dp);
\draw[accent dashed] (f0) -- node[left,edge label] {$w_0$} (d);
\draw[accent dashed] (f1) -- node[right,edge label] {$w_1$} (d);
\node at (0,-3.2) {(c) Auxiliary graph $B_D(S)$};
\end{scope}
\end{tikzpicture}
\caption{The root multigraph, oriented line multigraph, and auxiliary graph of Example~\ref{ex:mixed-obstruction}.
(a) Blue edges form $S$, with parallel copies $d,d'$.
(b) Blue arcs form $D[S]$.
(c) Orange dashed edges are contributed by $w_0$ and $w_1$, creating the triangle $f_0f_1d$.}
\label{fig:mixed-obstruction}
\end{figure}

\begin{example}\label{ex:mixed-obstruction}
Consider the orientation $D$ in Figure~\ref{fig:mixed-obstruction}(b).
Its root multigraph $H$ in panel~(a) is bipartite with parts $\{u,x,s\}$ and $\{v,y,t\}$ and has parallel edges $d,d'$.
Every clique of $D$ lies in one of the six cliques induced by stars of $H$ (Remark~\ref{rem:clique-family}).
In each of these cliques the irreversible arcs are acyclic, so $D$ is CA and hence kernel perfect by Theorem~\ref{thm:bkw}.

Put $S=\{f_0,f_1,f_2,f_3,d,d'\}$, so that $D[S]$ is the disjoint union of a directed $4$-cycle and a digon.
Both $w_0$ and $w_1$ belong to $T_D(S)$, with $N_D^+(w_0)\cap S=\{f_0,d\}$ and $N_D^+(w_1)\cap S=\{f_1,d\}$.
Their auxiliary edges complete the triangle $f_0f_1d$ in $B_D(S)$, shown in Figure~\ref{fig:mixed-obstruction}(c).
Thus $(S,\{w_0,w_1\})$ is an even-cycle obstruction, and $D$ is not KI.
In fact, assigning $1/2$ to $S$ and $0$ to $\{w_0,w_1\}$ gives a fractional vertex of $FK(D)$, as the proof of Theorem~\ref{thm:general-characterization} will show.

Consider also the induced subdigraph $J=D[\{d,d',w_0,w_1\}]$.
In any preference realization of $J$, the paths $d'\to w_0\to d$ and $d'\to w_1\to d$ would force $d\prec_t w_0\prec_t d'$ and $d\prec_s w_1\prec_s d'$, directing both parallel line edges from $d'$ to $d$ and contradicting the digon between $d$ and $d'$.
Thus neither $J$ nor $D$ admits a preference realization.
Yet the sole nonempty induced directed-cycle packing of $J$ is $S_0=\{d,d'\}$, for which $N_J^+(w_i)\cap S_0=\{d\}$ ($i=0,1$), so $T_J(S_0)=\varnothing$ and $B_J(S_0)$ is a single edge; by Theorem~\ref{thm:general-characterization}, $J$ is both KI and KM.
\end{example}

\paragraph{Proof overview.}
To prove Theorem~\ref{thm:general-characterization}, we first reduce the clique constraints to an indexed family (Section~\ref{sec:star-reduction}) and derive saturation identities and compatible orders (Section~\ref{sec:support-reductions}), then establish the primal equivalences \ref{item:gen-ki}$\Leftrightarrow$\ref{item:gen-bip}$\Leftrightarrow$\ref{item:gen-obs} (Section~\ref{sec:half-integrality}) and the dual equivalence \ref{item:gen-ki}$\Leftrightarrow$\ref{item:gen-km} (Section~\ref{sec:dual-proof}).

On the primal side, every induced-minimal failure of integrality admits a half-integral fractional vertex (Theorem~\ref{thm:minimal-half}).
When $FK(D)$ contains a strictly positive vector, saturation identities force compatible clique orders (Lemma~\ref{lem:active-orders}) to which Teo and Sethuraman's common-threshold rounding~\cite{TeoSeth98} applies.
If $D$ is induced-minimal nonideal and $x_z$ vanishes throughout $FK(D)$, then $FK(D-z)$ is integral by minimality.
Projecting out $x_z$ leaves $FK(D-z)$ cut by $x(N_D^+(z))\ge 1$, whose left-hand side takes values in $\{0,1,2\}$ at the vertices of $FK(D-z)$.
By Lemma~\ref{lem:half-decomposition}, all the graphs $B_D(S)$ are bipartite if and only if every half-integral feasible point on every induced restriction is the average of two kernel incidence vectors.
A nonintegral vertex cannot be such an average, so this decomposition property rules out every induced-minimal failure of integrality.
Conversely, a nonbipartite component of an auxiliary graph yields a nonintegral vertex on a suitable induced subdigraph.

On the dual side, assume that $D$ is KI.
Every vertex of $FK(D)$ is then a kernel incidence vector, at which each row of $\sigma(D)$ has slack $0$ or $1$.
Fulkerson's greedy peeling argument (Lemma~\ref{lem:binary-slack}) therefore reduces TDI to finding nonnegative integer dual certificates for integral objectives constant on $FK(D)$.
In the strictly positive case, the compatible clique orders define a prefix graph whose cycle-balance and path-elimination identities provide these certificates (Lemma~\ref{lem:prefix-lattice}); globally zero coordinates are handled inductively while keeping their domination rows (Lemmas~\ref{lem:zero-lift} and~\ref{lem:zero-step-tdi}).

\subsection{Indexed cliques and the kernel system}
\label{sec:star-reduction}

Fix a representation $L(H)$ of the underlying line multigraph.
The nonempty stars $C_i=\delta_H(i)$, indexed by $I=\{i\in V(H):\delta_H(i)\ne\varnothing\}$, form a family $\mathcal C=(C_i)_{i\in I}$ of cliques in $D$.
The family $\mathcal C$ may omit some cliques in $\mathcal C(D)$ and keeps both indices when two cliques coincide.
For each $e\in V(D)$, the set $I(e)=\{i\in I:e\in C_i\}$ has size two.
For $e\ne f$, the number of line edges joining them is $m_{ef}=|I(e)\cap I(f)|\in\{0,1,2\}$.
On induced subdigraphs we intersect the cliques with the new vertex set and discard empty intersections.

If $I(e)=\{i,j\}$, every neighbor of $e$ belongs to $C_i$ or $C_j$.
In particular, for every independent set $K$ of $D$,
\begin{equation}\label{eq:neighborhood-cover}
 N_D^+[e]\subseteq C_i\cup C_j,
 \qquad |K\cap N_D^+[e]|\le 2.
\end{equation}
This explains the role of $T_D(S)$. Among any three out-neighbors in $S$, two are adjacent and already have opposite colors in any alternating coloring of the cycles.

We retain only the indexed cliques in the capacity constraints of $\sigma(D)$, obtaining
\begin{equation}\label{eq:direct}
 \sigma_{\mathcal C}(D):\quad
 \begin{array}{ll}
 x_v\ge 0 & \forall v\in V(D),\\
 x(N_D^+[v])\ge 1 & \forall v\in V(D),\\
 x(C_i)\le 1 & \forall i\in I.
 \end{array}
\end{equation}
Up to duplicate rows, $\sigma_{\mathcal C}(D)$ is a subsystem of $\sigma(D)$.

\begin{lemma}\label{lem:redundant}
Let $D$ be a clique-acyclic orientation of a line multigraph with indexed cliques $\mathcal C$ as above.
Then $\sigma(D)$ and $\sigma_{\mathcal C}(D)$ define the same polytope, and $\sigma(D)$ is TDI if and only if $\sigma_{\mathcal C}(D)$ is TDI.
\end{lemma}
\begin{proof}
For any nonempty clique $Q$, choose a sink $r$ of the irreversible arcs in $D[Q]$ using CA.
Write $I(r)=\{i,j\}$ and $N=N_D^+[r]$.
Every neighbor of $r$ lies in $C_i\cup C_j$, so $Q\cup N\subseteq C_i\cup C_j$.
We also have $Q\cap N\subseteq C_i\cap C_j$.
Indeed, for $f\in(Q\cap N)\setminus\{r\}$, the arc $r\to f$ must have a reverse arc by the choice of $r$, so $m_{rf}=2$.

Thus $p=\chi_{C_i}+\chi_{C_j}-\chi_N-\chi_Q$ is a nonnegative integer vector.
Pairing each row normal with its right-hand side in $\le$ form gives
\begin{equation}\label{eq:triangle-span}
 (\chi_Q,1)=(\chi_{C_i},1)+(\chi_{C_j},1)+(-\chi_N,-1)
             +\sum_{v\in V(D)}p_v(-\chi_v,0).
\end{equation}
Thus each omitted inequality, including its right-hand side, is a nonnegative integer combination of rows of~\eqref{eq:direct}. This proves equality of the polytopes.

For any integral objective with finite optimum, substituting~\eqref{eq:triangle-span} for omitted rows converts an integral optimal dual for $\sigma(D)$ into one for $\sigma_{\mathcal C}(D)$ of the same value.
Conversely, sum multipliers of duplicate rows and extend by zeros to obtain an integral optimal dual for $\sigma(D)$.
\end{proof}

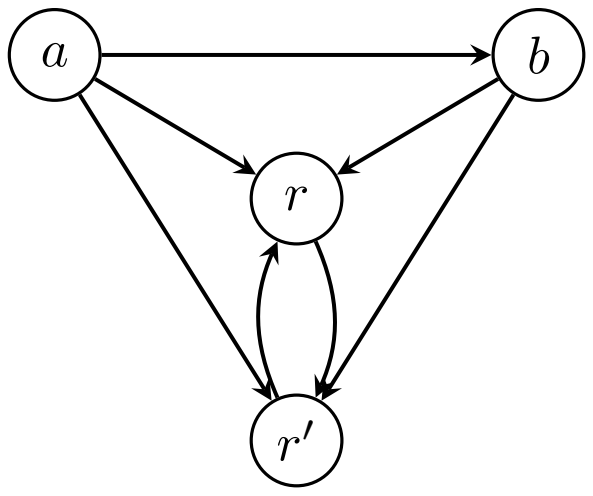
\begin{figure}[!htbp]
\centering
\begin{tikzpicture}[fig base,x=1cm,y=1cm]
\node[digraph vertex] (a) at (-1.6,1.75) {$a$};
\node[digraph vertex] (b) at (1.6,1.75) {$b$};
\node[digraph vertex] (r) at (0,0.8) {$r$};
\node[digraph vertex] (rp) at (0,-0.8) {$r'$};
\draw[secondary arc] (a) -- (b);
\draw[secondary arc] (a) -- (r);
\draw[secondary arc] (b) -- (r);
\draw[secondary arc] (a) -- (rp);
\draw[secondary arc] (b) -- (rp);
\draw[secondary arc] (r) to[bend left=24] (rp);
\draw[secondary arc] (rp) to[bend left=24] (r);
\node[anchor=west] at (2.8,0.4) {%
 \setlength{\tabcolsep}{5pt}%
 \renewcommand{\arraystretch}{1.12}%
 \begin{tabular}{lrrrrr}
 \toprule
 Normal & $a$ & $b$ & $r$ & $r'$ & RHS\\
 \midrule
 $\chi_A$ & $1$ & $0$ & $1$ & $1$ & $1$\\
 $\chi_B$ & $0$ & $1$ & $1$ & $1$ & $1$\\
 $-\chi_N$ & $0$ & $0$ & $-1$ & $-1$ & $-1$\\
 \midrule
 $\chi_Q$ & $1$ & $1$ & $1$ & $1$ & $1$\\
 \bottomrule
 \end{tabular}};
\end{tikzpicture}
\caption{Digraph $D$ and the integer combination recovering the clique inequality for $Q$.}
\label{fig:triangle-row-cover}
\end{figure}

\begin{example}\label{ex:triangle-row-cover}
In Figure~\ref{fig:triangle-row-cover}, the indexed cliques of $D$ are $A=\{a,r,r'\}$, $B=\{b,r,r'\}$, and $\{a,b\}$.
The whole vertex set $Q=\{a,b,r,r'\}$ is a clique.
The irreversible arcs have a sink $r$ with $N=N_D^+[r]=\{r,r'\}$.
Both $r$ and $r'$ are counted twice by $A$ and $B$, once for $Q$ and once for $N$.
Thus $p=0$ in~\eqref{eq:triangle-span}.
\end{example}

\subsection{Support saturation and compatible clique orders}
\label{sec:support-reductions}

Call the equivalence classes of the relation $I(e)=I(f)$ the \emph{double classes} of $D$ with respect to $\mathcal C$.
Distinct vertices $e,f$ belong to the same double class exactly when $m_{ef}=2$.
Their two line edges may initially point in the same direction.
Define the \emph{positive support} of $FK(D)$ by
\[
 R=\{e\in V(D):x_e>0\text{ for some }x\in FK(D)\}.
\]
The first two conclusions below are analogues of the saturation identities of Abeledo and Rothblum~\cite[Theorems~4.2 and~4.5]{AbeRoth94} for simple preference systems.
The third determines the arcs within each double class on $R$.

\begin{lemma}\label{lem:saturation}
Let $D$ be a clique-acyclic orientation of a line multigraph with indexed cliques $\mathcal C=(C_i)_{i\in I}$ and positive support $R$.
Then:
\begin{enumerate}
\item\label{item:sat-clique} $x(C_i)=1$ for every $x\in FK(D)$ and every $i\in I$ with $C_i\cap R\ne\varnothing$;
\item\label{item:sat-dom} $x(N_D^+[e])=1$ for every $x\in FK(D)$ and every $e\in R$;
\item\label{item:sat-digon} if distinct $e,f\in R$ satisfy $m_{ef}=2$, then $e$ and $f$ form a digon.
\end{enumerate}
\end{lemma}
\begin{proof}
Let $\mathcal P_1$ be the family of unordered pairs $\{e,f\}$ of distinct vertices with $m_{ef}=2$ that do not form a digon (so their two parallel line edges point in the same direction).
For $x\in\R^{V(D)}$, write $s_i=x(C_i)$ and $q_e=x(N_D^+[e])$.
Expanding both sums by vertices and unordered pairs gives
\begin{equation}\label{eq:saturation}
 \sum_{e\in V(D)} x_e q_e=\frac12\sum_{i\in I} s_i^2
 -\sum_{\{e,f\}\in\mathcal P_1}x_e x_f.
\end{equation}
Indeed, each $e$ lies in two indexed cliques, so $x_e^2$ appears with coefficient $1$ on both sides.
For distinct $e,f$, the clique-square sum counts $x_ex_f$ once per common indexed clique, whereas the domination sum counts it once per arc direction between $e$ and $f$; these counts differ (by $1$) exactly when $\{e,f\}\in\mathcal P_1$, since a repeated arc in one direction contributes once to $N_D^+[e]$.

Let $x\in FK(D)$. Then $x\ge 0$, $q_e\ge 1$, and $0\le s_i\le 1$ (since each $C_i$ is a clique of $D$).
Because each vertex belongs to two indexed cliques,~\eqref{eq:saturation} yields
\[
 \sum_{e\in V(D)} x_e\le\sum_{e\in V(D)} x_e q_e\le\frac12\sum_{i\in I} s_i^2
 \le\frac12\sum_{i\in I} s_i=\sum_{e\in V(D)} x_e.
\]
Equality holds throughout: for every $x\in FK(D)$, we have $s_i\in\{0,1\}$ for all $i\in I$, $q_e=1$ whenever $x_e>0$, and $x_ex_f=0$ for every $\{e,f\}\in\mathcal P_1$.

If $R=\varnothing$, all three claims hold vacuously.
For $e\in R$, choose $y\in FK(D)$ with $y_e>0$.
For any $x\in FK(D)$, the midpoint $z=(x+y)/2\in FK(D)$ has $z_e>0$ and thus $z(N_D^+[e])=1$; since $x(N_D^+[e]),y(N_D^+[e])\ge 1$, both equal $1$, giving~\ref{item:sat-dom}.
Similarly, if $C_i\cap R\ne\varnothing$, choose $e\in C_i\cap R$ and $y,z$ as above; then $z(C_i)>0$ forces $z(C_i)=1$, and $x(C_i),y(C_i)\le 1$ forces $x(C_i)=1$, giving~\ref{item:sat-clique}.
Finally, if distinct $e,f\in R$ satisfy $m_{ef}=2$, averaging feasible points positive at $e$ and $f$ yields a feasible point positive at both, excluding $\{e,f\}\in\mathcal P_1$ and proving~\ref{item:sat-digon}.
\end{proof}

When $FK(D)$ contains a strictly positive vector, the irreversible arcs order the vertices of each indexed clique up to choices within its double classes.
Tight domination lets us make these choices consistently across intersecting cliques.

\begin{lemma}\label{lem:active-orders}
Let $D$ be a clique-acyclic orientation of a line multigraph with indexed cliques $\mathcal C$.
If $FK(D)$ contains a strictly positive vector, then there are strict linear orders $\prec_i$ on $C_i$, $i\in I$, satisfying the following conditions.
\begin{enumerate}
\item\label{item:order-irr} For every irreversible arc $e\to f$ in $D[C_i]$, we have $f\prec_i e$.
\item\label{item:order-rev} For $i\ne j$, the restrictions of $\prec_i$ and $\prec_j$ to $C_i\cap C_j$ are reverses of each other.
\end{enumerate}
\end{lemma}
\begin{proof}
If $V(D)=\varnothing$, take the empty family of orders.
Otherwise fix $\bar x\in FK(D)$ with $\bar x>0$, so $R=V(D)$.
By Lemma~\ref{lem:saturation}, each pair with $m_{ef}=2$ forms a digon, and all indexed clique rows and domination rows are tight throughout $FK(D)$.
For each $i\in I$, let $D_i^{\mathrm{irr}}$ be the digraph of irreversible arcs on $C_i$; by CA, $D_i^{\mathrm{irr}}$ is acyclic.
Two vertices in $C_i$ have no arc in $D_i^{\mathrm{irr}}$ if they lie in the same double class, and exactly one arc otherwise.

\emph{External neighborhoods form chains.}
Let $P$ be a double class contained in $C_i$ and $C_j$ ($i\ne j$).
For each $e\in P$, put
\[
 O_i(e)=N_D^+(e)\cap(C_i\setminus P),
 \qquad
 O_j(e)=N_D^+(e)\cap(C_j\setminus P).
\]
If $O_i(e)$ and $O_i(f)$ were incomparable for some $e,f\in P$, we could pick $a\in O_i(e)\setminus O_i(f)$ and $b\in O_i(f)\setminus O_i(e)$.
Since $a,b\notin P$, each shares only $C_i$ with $e$ and $f$, so the absent out-arcs force the reverse arcs $a\to f$ and $b\to e$.
Then $e\to a\to f\to b\to e$ is a directed $4$-cycle in $D_i^{\mathrm{irr}}$ (any digons within $\{e,f\}$ or $\{a,b\}$ do not affect these four irreversible arcs), contradicting acyclicity.
Thus $\{O_i(e):e\in P\}$ is linearly ordered by inclusion, and symmetrically for $\{O_j(e):e\in P\}$.

\emph{Tight domination reverses the two chains.}
Because all distinct pairs in $P$ form digons and no vertex outside $P$ lies in both $C_i$ and $C_j$, the closed out-neighborhood of $e\in P$ is $P\mathbin{\dot\cup} O_i(e)\mathbin{\dot\cup} O_j(e)$.
Tight domination at $e$ gives
\[
 \bar x(O_i(e))+\bar x(O_j(e))=1-\bar x(P)
 \qquad(e\in P).
\]
Since $\bar x>0$ and both families are nested, a strict inclusion $O_i(e)\subsetneq O_i(f)$ strictly increases $\bar x(O_i(\cdot))$, forcing a strict decrease in $\bar x(O_j(\cdot))$ and hence $O_j(f)\subsetneq O_j(e)$.
Likewise, $O_i(e)=O_i(f)$ forces equal weights on $O_j(e)$ and $O_j(f)$, and hence equality of the sets.
By symmetry between $i$ and $j$,
\[
 O_i(e)\subsetneq O_i(f)\ \Longleftrightarrow\ O_j(f)\subsetneq O_j(e),
 \qquad
 O_i(e)=O_i(f)\ \Longleftrightarrow\ O_j(e)=O_j(f).
\]
Therefore $C_i$ and $C_j$ partition $P$ into the same equal-neighborhood classes, ordered inversely by inclusion.

\emph{Contract twins and order the quotient.}
In each $D_i^{\mathrm{irr}}$, partition every contained double class into these equal-neighborhood classes.
Two vertices in the same class are nonadjacent in $D_i^{\mathrm{irr}}$ and have identical out-neighbors (and hence identical in-neighbors) outside their double class; they are twins in $D_i^{\mathrm{irr}}$.
Contracting each class to a block (keeping distinct double classes separate) yields a loopless quotient digraph in which an arc between two blocks occurs for all pairs of representatives or for none.
Any directed cycle of blocks would lift, via one representative per block, to a directed cycle in $D_i^{\mathrm{irr}}$; hence the quotient is acyclic and admits a topological ordering.

Moreover, the relative position of distinct classes of $P$ is forced in every topological ordering: if $O_i(e)\subsetneq O_i(f)$, taking $a\in O_i(f)\setminus O_i(e)$ gives the irreversible path $f\to a\to e$ across three distinct blocks in $D_i^{\mathrm{irr}}$, so the block of $f$ precedes that of $e$ in $C_i$, while $O_j(f)\subsetneq O_j(e)$ forces the block of $e$ to precede that of $f$ in $C_j$.
Reversing each topological block ordering yields a linear order $\prec_i$ on the blocks of $C_i$ such that every irreversible arc $a\to b$ between distinct blocks satisfies $b\prec_i a$, and distinct classes of $P$ stand in opposite relative orders in $C_i$ and $C_j$.

\emph{Resolve ties oppositely.}
For each equal-neighborhood class of each double class $P$, choose an arbitrary strict linear order within one of its two cliques and the reverse order within the other, and expand the block orders accordingly.
Members of a block are twins toward all vertices outside their double class, so expansion preserves $b\prec_i a$ for every irreversible arc $a\to b$ in $D[C_i]$.
Any nonempty intersection $C_i\cap C_j$ with $i\ne j$ is a double class.
The two orders are opposite on it, both between blocks by the forced paths and within blocks by construction.
\end{proof}

We call orders satisfying conditions~\ref{item:order-irr} and~\ref{item:order-rev} of Lemma~\ref{lem:active-orders} \emph{compatible clique orders}.
In the representation $L(H)$, these orders also give a preference realization of $D$ in the sense of Section~\ref{sec:line-ca}.
For $m_{ef}=1$, condition~\ref{item:order-irr} gives the prescribed direction between $e$ and $f$.
For $m_{ef}=2$, condition~\ref{item:order-rev} gives one arc in each direction, as required by Lemma~\ref{lem:saturation}\ref{item:sat-digon}.
Isolated vertices of $H$ receive empty orders.

\paragraph{Domination rows in prefix form.}
Whenever $FK(D)$ contains a strictly positive vector, fix compatible clique orders as in Lemma~\ref{lem:active-orders}.
List each $C_i$ as $e_{i,1}\prec_i e_{i,2}\prec_i\cdots\prec_i e_{i,d_i}$, where $d_i=|C_i|$.
For $x\in\R^{V(D)}$, define the \emph{prefix sums}
\[
 t_{i,0}(x)=0,\qquad
 t_{i,r}(x)=\sum_{h=1}^r x_{e_{i,h}}\quad(1\le r\le d_i),
\]
omitting the argument $x$ when clear.
For $e\in C_i\cap C_j$ ($i\ne j$), let $P_i(e)$ and $P_j(e)$ be the sets of vertices strictly preceding $e$ in $\prec_i$ and $\prec_j$, respectively.
A vertex sharing exactly one indexed clique with $e$ precedes $e$ there if and only if it is an out-neighbor of $e$.
Every other vertex in the double class of $e$ forms a digon with $e$ and precedes it in exactly one of the two orders.
Hence $N_D^+[e]=\{e\}\mathbin{\dot\cup} P_i(e)\mathbin{\dot\cup} P_j(e)$, and for every $x\in\R^{V(D)}$,
\begin{equation}\label{eq:domination-prefix}
 x(N_D^+[e])=x_e+\sum_{f\in P_i(e)}x_f+\sum_{f\in P_j(e)}x_f.
\end{equation}

\subsection{Half-integral witnesses and the primal equivalences}
\label{sec:half-integrality}

Using the prefix representation~\eqref{eq:domination-prefix}, we adapt Teo and Sethuraman's threshold-rounding argument~\cite[p.~884]{TeoSeth98} to the case where $FK(D)$ contains a strictly positive vector.

\begin{lemma}\label{lem:prefix-equations}
Let $D$ be a clique-acyclic orientation of a line multigraph.
If $FK(D)$ contains a strictly positive vector, then every vertex of $FK(D)$ is half-integral.
\end{lemma}
\begin{proof}
The empty digraph is immediate, so assume $V(D)\ne\varnothing$.
The hypothesis gives $R=V(D)$, so by Lemmas~\ref{lem:redundant} and~\ref{lem:saturation}, $FK(D)$ is defined by $x\ge 0$ together with the equalities $x(C_i)=1$ ($i\in I$) and $x(N_D^+[e])=1$ ($e\in V(D)$).

\emph{Prefix reformulation.}
Fix the clique orders and prefix sums from Section~\ref{sec:support-reductions}.
For $e\in V(D)$ at positions $r_i$ in $C_i$ and $r_j$ in $C_j$, identity~\eqref{eq:domination-prefix} writes $x(N_D^+[e])=1$ as $x_e+t_{i,r_i-1}+t_{j,r_j-1}=1$.
Substituting $x_e=t_{i,r_i}-t_{i,r_i-1}$ and $x_e=t_{j,r_j}-t_{j,r_j-1}$ respectively yields the pair of equations
\begin{equation}\label{eq:prefix-pairs}
 t_{i,r_i}+t_{j,r_j-1}=1,\qquad
 t_{i,r_i-1}+t_{j,r_j}=1,
\end{equation}
together with $t_{i,0}=0$, $t_{i,d_i}=1$, and $t_{i,r-1}\le t_{i,r}$ ($i\in I$, $1\le r\le d_i$).
Conversely, subtracting the two equations in~\eqref{eq:prefix-pairs} gives $t_{i,r_i}-t_{i,r_i-1}=t_{j,r_j}-t_{j,r_j-1}\ge 0$.
Setting $x_e$ to this common increment recovers the prefix sums, the indexed clique equalities (from $t_{i,d_i}=1$), and the domination equalities (from~\eqref{eq:prefix-pairs}).
This establishes an affine bijection between $FK(D)$ and the prefix system.

\emph{Common-threshold rounding.}
For $0<\theta<1/2$, define $R_\theta:[0,1]\to\{0,1/2,1\}$ by
\[
 R_\theta(s)=
 \begin{cases}
 0,&0\le s<\theta,\\
 1/2,&\theta\le s\le 1-\theta,\\
 1,&1-\theta<s\le 1.
 \end{cases}
\]
This map is nondecreasing, fixes $0$ and $1$, and satisfies $R_\theta(1-s)=1-R_\theta(s)$ for all $s\in[0,1]$, including at $\theta$ and $1-\theta$.
Given $x\in FK(D)$ with prefixes $t_{i,r}$, applying $R_\theta$ uniformly to all $t_{i,r}$ preserves monotonicity, boundary values, and both equations in~\eqref{eq:prefix-pairs}, producing a half-integral feasible vector $x^\theta\in FK(D)\cap\{0,1/2,1\}^{V(D)}$.

To express $x$ as a finite convex combination of such vectors, list the distinct elements of
\[
 \{0,1/2\}\cup\{\min\{t_{i,r},1-t_{i,r}\}:i\in I,\ 0\le r\le d_i\}
\]
as $0=\tau_0<\tau_1<\cdots<\tau_m=1/2$.
For $1\le k\le m$, put $\theta_k=(\tau_{k-1}+\tau_k)/2$ and $\lambda_k=2(\tau_k-\tau_{k-1})>0$, so that $\sum_{k=1}^m\lambda_k=1$.
At each breakpoint $s=\tau_j$, the value $R_{\theta_k}(s)$ is $1/2$ for $k\le j$ and $0$ for $k>j$, so $\sum_{k=1}^m\lambda_k R_{\theta_k}(s)=\frac12\sum_{k=1}^j\lambda_k=s$.
For every prefix value $s=t_{i,r}$, either $s$ or $1-s$ is a breakpoint. Thus $\sum_{k=1}^m\lambda_k R_{\theta_k}(s)=s$ for every such $s$ by the symmetry $R_\theta(1-s)=1-R_\theta(s)$.
Taking consecutive prefix differences gives $x=\sum_{k=1}^m\lambda_k x^{\theta_k}$.
Every vertex of $FK(D)$ must therefore equal some $x^{\theta_k}$ and hence be half-integral.
\end{proof}

If $FK(D)$ contains no strictly positive vector, some coordinate $x_z$ vanishes throughout $FK(D)$, since otherwise we could average feasible points positive in the respective coordinates.
To see why its domination row matters, consider the orientation on $\{a,b,z\}$ consisting of a digon between $a$ and $b$ and the arcs $z\to a$ and $b\to z$.
Its indexed cliques are $\{a,b,z\}$, $\{a,b\}$, and $\{z\}$.
Domination at $a$ gives $x_a+x_b\ge 1$, so the clique inequality forces $x_z=0$.
Domination at $z$ then forces $x_a=1$. Deleting $z$ together with its row leaves the entire segment $x_a+x_b=1$, $x_a,x_b\ge 0$.
Here and in Section~\ref{sec:dual-proof}, we therefore handle globally zero coordinates one at a time while retaining their domination rows.

When $D$ is induced-minimal nonideal and some coordinate $x_z$ vanishes identically on $FK(D)$, setting $x_z=0$ reduces $FK(D)$ to the integral polytope $FK(D-z)$ cut by the single retained inequality $x(N_D^+(z))\ge 1$.
By~\eqref{eq:neighborhood-cover}, every kernel of $D-z$ meets $N_D^+(z)$ in $0$, $1$, or $2$ vertices.

\begin{lemma}\label{lem:one-cut-half}
Let $Q\subseteq\R^n$ be an integral polytope, and let $c\in\Z^n$ satisfy $c^Tv\in\{0,1,2\}$ for every vertex $v$ of $Q$.
Then every vertex of $Q\cap\{x\in\R^n:c^Tx\ge 1\}$ is either a vertex of $Q$ or the midpoint of two vertices of $Q$.
\end{lemma}
\begin{proof}
Let $x$ be a vertex of $Q\cap\{c^Tx\ge 1\}$ that is not a vertex of $Q$, and let $F$ be the minimal face of $Q$ containing $x$.
Then $c^Tx=1$, and $x$ lies in the relative interior of $F$.
If $\dim F\ge 2$, the tangent space of $F$ contains a nonzero vector $d$ with $c^Td=0$, so $x\pm\epsilon d\in Q\cap\{c^Tx\ge 1\}$ for small $\epsilon>0$, contradicting that $x$ is a vertex.
Thus $F$ is an edge of $Q$.
Since $c^Tx=1$ and the values of $c^T$ at the two endpoints of $F$ belong to $\{0,1,2\}$ (and cannot both be $1$), one endpoint has value $0$ and the other has value $2$.
Hence $x$ is their midpoint.
\end{proof}

\begin{theorem}\label{thm:minimal-half}
Let $D$ be an induced-minimal nonideal clique-acyclic orientation of a line multigraph.
Then every vertex of $FK(D)$ is half-integral; in particular, $FK(D)$ has a nonintegral half-integral vertex.
\end{theorem}
\begin{proof}
First, $FK(D)$ is nonintegral: otherwise, since every proper induced subdigraph of $D$ is KI, $D$ would be KI.
Moreover, $FK(D)\ne\varnothing$ by Lemma~\ref{lem:fk-nonempty}.
If every coordinate is positive at some point of $FK(D)$, averaging such points yields a strictly positive vector in $FK(D)$, and Lemma~\ref{lem:prefix-equations} gives half-integrality.

Otherwise, some coordinate $x_z$ vanishes throughout $FK(D)$.
Setting $x_z=0$ while retaining all rows of $\sigma(D)$ identifies $FK(D)$ (via dropping coordinate $z$) with
\[
 FK(D-z)\cap\{x\in\R^{V(D)\setminus\{z\}}:x(N_D^+(z))\ge 1\},
\]
since remaining domination rows restrict to those of $D-z$, and projected clique rows are clique rows of $D-z$, duplicates, or trivial inequalities such as $0\le 1$.
By minimality, $FK(D-z)$ is integral, so its vertices are kernel incidence vectors of $D-z$.
Each such kernel is independent in $D$, so~\eqref{eq:neighborhood-cover} bounds the cut value at each vertex by $2$.
Lemma~\ref{lem:one-cut-half} implies that every vertex of the cut polytope, and hence of $FK(D)$, is half-integral.
\end{proof}

We now connect half-integral feasible points to induced directed-cycle packings and bipartiteness of $B_D(S)$.

\begin{lemma}\label{lem:half-support}
Let $D$ be a clique-acyclic orientation of a line multigraph and let $x\in FK(D)\cap\{0,1/2,1\}^{V(D)}$.
Then $S=\{e\in V(D):x_e=1/2\}$ is an induced directed-cycle packing in $D$.
Moreover, if $D$ is kernel perfect, every cycle of $D[S]$ is even.
\end{lemma}
\begin{proof}
The clique inequalities exclude triangles in $D[S]$, since three vertices of $S$ have total weight $3/2$.
They also exclude any adjacency between $S$ and a vertex of weight $1$.
Thus each vertex of $S$ has at most two neighbors in $S$, at most one in each of its two indexed cliques, and domination forces at least one out-neighbor in $S$.

If $e,f\in S$ satisfy $m_{ef}=2$, then every other neighbor of either vertex is adjacent to both.
Since $D[S]$ is triangle-free, $\{e,f\}$ is an isolated component, and domination forces a digon.
In the remaining components, each adjacent pair is joined by a single arc.
Each underlying component is either a path or a cycle, and every such cycle has length at least $4$.
A path on $r$ vertices has only $r-1$ arcs and cannot give all $r$ vertices an outgoing arc.
On each cycle the number of arcs equals the number of vertices, so every vertex has out-degree $1$ and the cycle is directed.
If $D$ is kernel perfect, no cycle component can be odd, since an induced directed odd cycle has no kernel.
\end{proof}

\begin{lemma}\label{lem:half-decomposition}
Let $D$ be a clique-acyclic orientation of a line multigraph.
The following are equivalent:
\begin{enumerate}
\item\label{item:hd-bip} $B_D(S)$ is bipartite for every induced directed-cycle packing $S\subseteq V(D)$;
\item\label{item:hd-avg} for every induced subdigraph $J$ of $D$, every point $x\in FK(J)\cap\{0,1/2,1\}^{V(J)}$ is the average of the incidence vectors of two (not necessarily distinct) kernels of $J$.
\end{enumerate}
\end{lemma}
\begin{proof}
Suppose~\ref{item:hd-bip} holds, and let $x\in FK(J)\cap\{0,1/2,1\}^{V(J)}$ for an induced subdigraph $J$ of $D$.
Set $M=\{e\in V(J):x_e=1\}$ and $S=\{e\in V(J):x_e=1/2\}$.
If $S=\varnothing$, then $x=\chi_M$ is already a kernel incidence vector (including when $V(J)=\varnothing$), and we take both kernels equal to $M$.
Otherwise, the clique inequalities make $M$ independent and nonadjacent to $S$, while Lemma~\ref{lem:half-support} implies that $S$ is an induced directed-cycle packing in $J$ and thus in $D$.
Every $z\in T_J(S)$ has the same two out-neighbors in $S$ within $D$, so $B_J(S)$ is a subgraph of $B_D(S)$ and is bipartite.
Choose a bipartition $S=S_0\mathbin{\dot\cup}S_1$ of $B_J(S)$ and put $K_0=M\cup S_0$ and $K_1=M\cup S_1$.

Each $K_i$ is independent because consecutive vertices along every cycle of $J[S]$ receive opposite colors and no arcs join $M$ to $S$.
For domination, take $v\in V(J)$.
If $N_J^+[v]\cap M\ne\varnothing$, both $K_0$ and $K_1$ dominate $v$.
Otherwise, $x(N_J^+[v])\ge 1$ requires $|N_J^+[v]\cap S|\ge 2$.
If $v\in S$, then $v$ and its cycle successor in $J[S]$ have opposite colors; if $v\notin S$ and $|N_J^+(v)\cap S|=2$, then $v\in T_J(S)$ contributes an edge of $B_J(S)$ between its two out-neighbors in $S$, separating them.
If $v\notin S$ has at least three out-neighbors in $S$, two of them belong to a common indexed clique by~\eqref{eq:neighborhood-cover}.
They are adjacent in $J[S]$ and again have opposite colors.
Hence $K_0$ and $K_1$ are both kernels of $J$, with $\frac12(\chi_{K_0}+\chi_{K_1})=x$.

Conversely, assume~\ref{item:hd-avg} and let $S\subseteq V(D)$ be an induced directed-cycle packing.
If $S=\varnothing$, then $B_D(S)$ is bipartite.
Otherwise put $J=D[S\cup T_D(S)]$ and define $x\in\R^{V(J)}$ by $x_e=1/2$ on $S$ and $x_z=0$ on $T_D(S)$.
Since CA excludes induced directed triangles, every clique meets $S$ in at most two vertices.
For each $e\in S$, the set $N_J^+[e]\cap S$ consists of $e$ and its cycle successor. Each $z\in T_D(S)$ has exactly two out-neighbors in $S$.
Thus every domination row has load $1$, and $x\in FK(J)$.
Decomposing $x=\frac12(\chi_{K_0}+\chi_{K_1})$ into two kernels $K_0,K_1$ of $J$ places every vertex of $S$ in one of $K_0,K_1$ and every vertex of $T_D(S)$ in neither.
As noted after Theorem~\ref{thm:general-characterization}, this partition of $S$ into two kernels of $J$ bipartitions $B_D(S)$.
\end{proof}

We now prove the primal equivalences of Theorem~\ref{thm:general-characterization}.

\begin{proof}[Proof of Theorem~\ref{thm:general-characterization}: primal equivalences]
\emph{\ref{item:gen-ki}$\Rightarrow$\ref{item:gen-bip}.}
Suppose $B_D(S)$ has a nonbipartite connected component $W$ for some induced directed-cycle packing $S\subseteq V(D)$.
Since cycle edges join all vertices of each cycle in $D[S]$, the set $S_0=V(W)$ is a union of vertex sets of cycle components of $D[S]$.
Let $T_0\subseteq T_D(S)$ consist of the vertices whose two out-neighbors in $S$ belong to $S_0$ (necessarily in the same auxiliary component), and set $J=D[S_0\cup T_0]$.
By construction, $T_J(S_0)=T_0$ and $B_J(S_0)=B_D(S_0,T_0)=W$.
Define $x\in\R^{V(J)}$ by $x_e=1/2$ for $e\in S_0$ and $x_z=0$ for $z\in T_0$.
As in Lemma~\ref{lem:half-decomposition}, we have $x\in FK(J)$.

Let $\delta\in\R^{V(J)}$ satisfy $x\pm\epsilon\delta\in FK(J)$ for some $\epsilon>0$.
Tight nonnegativity constraints force $\delta_z=0$ for all $z\in T_0$.
For each edge $ef$ of $W$, either $e$ and $f$ are consecutive on a cycle of $D[S_0]$ (so the tight clique row $x_e+x_f\le 1$ forces $\delta_e+\delta_f=0$), or $\{e,f\}=N_J^+(z)\cap S_0$ for some $z\in T_0$ (so the tight domination row $x(N_J^+[z])\ge 1$, together with $\delta=0$ on $T_0$, forces $\delta_e+\delta_f=0$).
Because $W$ is connected and contains an odd cycle, these equations force $\delta_e=0$ for all $e\in S_0$.
Hence $\delta=0$, so $x$ is a nonintegral vertex of $FK(J)$ and $D$ is not KI.

\emph{\ref{item:gen-bip}$\Rightarrow$\ref{item:gen-ki}.}
Suppose~\ref{item:gen-bip} holds but $D$ is not KI.
Let $J$ be an induced-minimal nonideal subdigraph of $D$.
By Theorem~\ref{thm:minimal-half}, $FK(J)$ has a nonintegral half-integral vertex $x$.
By Lemma~\ref{lem:half-decomposition}, $x$ is the average of two kernel incidence vectors of $J$, which are distinct because $x$ is nonintegral, contradicting that $x$ is a vertex of $FK(J)$.

\emph{\ref{item:gen-bip}$\Rightarrow$\ref{item:gen-obs}.}
If~\ref{item:gen-bip} holds, then $D$ is KI by \ref{item:gen-bip}$\Rightarrow$\ref{item:gen-ki}, hence kernel perfect by Corollary~\ref{cor:ki-ca-kernel-perfect}.
Moreover, $D$ cannot contain an induced even-cycle obstruction $(S,T)$, as $B_D(S,T)$ is a subgraph of $B_D(S)$ with a nonbipartite component.

\emph{\ref{item:gen-obs}$\Rightarrow$\ref{item:gen-bip}.}
Suppose~\ref{item:gen-obs} holds and $B_D(S)$ has a nonbipartite connected component $W$ for some induced directed-cycle packing $S$.
Kernel perfectness excludes induced directed odd cycles, so every cycle of $D[S]$ is even.
Constructing $(S_0,T_0)$ from $W$ as in \ref{item:gen-ki}$\Rightarrow$\ref{item:gen-bip} produces an induced even-cycle obstruction in $D$, contradicting~\ref{item:gen-obs}.
\end{proof}

\subsection{Integral dual certificates and total dual integrality}
\label{sec:dual-proof}

It remains to show that if $D$ is kernel ideal, then it is kernel Mengerian.
At every kernel incidence vector, each row of $\sigma(D)$ has slack $0$ or $1$.
Indeed, a clique contains at most one kernel vertex, and domination and~\eqref{eq:neighborhood-cover} ensure that $N_D^+[v]$ contains one or two.
The following lemma adapts Fulkerson's greedy peeling argument~\cite{Fulk72} to reduce TDI of any such $\{0,1\}$-slack system to finding nonnegative integer certificates for constant objectives.

\begin{lemma}\label{lem:binary-slack}
Let $P=\{x\in\R^n:Ax\le b\}$ be a nonempty integral polytope with $A,b$ integral, and suppose that every row of $Ax\le b$ has slack $0$ or $1$ at every vertex of $P$.
Then $Ax\le b$ is TDI if and only if every $w\in\Z^n$ for which $w^Tx$ is constant on $P$ is a nonnegative integer combination of the coefficient vectors of rows of $Ax\le b$ that are globally tight on $P$.
\end{lemma}
\begin{proof}
Write the rows of $Ax\le b$ as $r_i^Tx\le b_i$, let $\mathcal V$ be the vertex set of $P$, and let $p=|\mathcal V|^{-1}\sum_{u\in\mathcal V}u$ be the average of $\mathcal V$, so a row is tight at $p$ if and only if it is globally tight on $P$.
If $Ax\le b$ is TDI and $w\in\Z^n$ is constant on $P$, then $p$ maximizes $w^Tx$ on $P$, so complementary slackness at $p$ restricts any integral optimal dual for $w$ to globally tight rows.

Conversely, assume every constant integral objective admits such a representation.
Fix $w\in\Z^n$ and a vertex $v\in\mathcal V$ maximizing $w^Tx$ over $P$.
Set $c=w$; we repeatedly subtract a row normal $r_i$ tight at $v$ while keeping $v$ optimal.
If $c^Tx$ is not constant on $P$, let $q$ be the average of the vertices in $\mathcal V$ optimal for $c$.
Some row $r_i^Tx\le b_i$ is tight at $q$ without being globally tight on $P$.
Otherwise, every row tight at $q$ would also be tight at $p$, so $q+\epsilon(q-p)\in P$ for all sufficiently small $\epsilon>0$.
Since $c^Tq>c^Tp$, this point has objective value $c^Tq+\epsilon(c^Tq-c^Tp)>c^Tq$, contradicting the optimality of $q$.
Since $r_i^Tx\le b_i$ is tight at $q$, it is tight at every currently optimal vertex, including $v$.
Set $\widetilde c=c-r_i$.
For every $u\in\mathcal V$,
\[
 \widetilde c^T(v-u)=c^T(v-u)-(b_i-r_i^Tu).
\]
If $u$ is optimal for $c$, then $c^T(v-u)=0$ and $b_i-r_i^Tu=0$, so $\widetilde c^T(v-u)=0$.
Otherwise, the integer gap $c^T(v-u)$ is at least $1$, while $b_i-r_i^Tu\in\{0,1\}$, so $\widetilde c^T(v-u)\ge 0$.
Thus $v$ remains optimal for $\widetilde c$; moreover, because $r_i^Tx\le b_i$ is not globally tight, $b_i-r_i^Tu=1$ for at least one nonoptimal $u\in\mathcal V$, so the nonnegative integer $\sum_{u\in\mathcal V}c^T(v-u)$ strictly decreases.
The iteration terminates at an integral vector $c_0$ constant on $P$, expressing $w-c_0$ as a nonnegative integer combination of rows tight at $v$.
By hypothesis, $c_0$ is also a nonnegative integer combination of globally tight rows (which are tight at $v$).
Combining the two representations gives an integral optimal dual for $w$, proving TDI.
\end{proof}

We next construct the constant-objective certificates required by Lemma~\ref{lem:binary-slack} when $FK(D)$ contains a strictly positive vector.

\begin{lemma}\label{lem:prefix-lattice}
Let $D$ be a clique-acyclic orientation of a line multigraph with indexed cliques $\mathcal C=(C_i)_{i\in I}$.
Suppose $FK(D)$ contains a strictly positive vector and $D$ has a kernel.
If $w\in\Z^{V(D)}$ is such that $w^Tx$ is constant on $FK(D)$, then
\[
 w=\sum_{i\in I}\beta_i\chi_{C_i}-\sum_{e\in V(D)}\alpha_e\chi_{N_D^+[e]}
\]
for some nonnegative integers $\beta_i$ and $\alpha_e$.
\end{lemma}
\begin{proof}
If $V(D)=\varnothing$, the claim is vacuous.
Otherwise $R=V(D)$, so all indexed clique rows and domination rows are globally tight on $FK(D)$ by Lemma~\ref{lem:saturation}.
Since $FK(D)$ is a rational polytope containing a strictly positive point, it contains a rational point $\bar x>0$.

\emph{The prefix graph.}
Fix the clique orders and prefix sums $t_{i,r}$ from Section~\ref{sec:support-reductions}.
Form a multigraph $\Gamma$ having one vertex $p=(i,r)$ for each indexed prefix $t_{i,r}$ ($i\in I$, $0\le r\le d_i$).
The indices distinguish the prefixes even when two indexed cliques coincide as sets.
Call $p=(i,0)$ and $p=(i,d_i)$ \emph{boundary vertices}.
For each $e\in V(D)$ at positions $r_i$ in $C_i$ and $r_j$ in $C_j$, add two edges labeled $e$, joining $(i,r_i)$ to $(j,r_j-1)$ and $(i,r_i-1)$ to $(j,r_j)$, corresponding to the two equations in~\eqref{eq:prefix-pairs}.
Every boundary vertex has degree $1$ in $\Gamma$, whereas every interior vertex $(i,r)$ ($0<r<d_i$) has degree $2$ (incident with one edge labeled $e_{i,r}$ and one labeled $e_{i,r+1}$).
Hence each connected component of $\Gamma$ is either a path between two boundary vertices or a cycle of interior vertices (possibly a $2$-cycle of parallel edges).
By~\eqref{eq:domination-prefix}, for every vector $x$ and every edge $pq$ of $\Gamma$ labeled $e$, we have $t_p(x)+t_q(x)=x(N_D^+[e])$.

Evaluating the prefixes at a kernel of $D$ assigns each vertex of $\Gamma$ a value in $\{0,1\}$ so that adjacent vertices sum to $1$.
Every cycle component of $\Gamma$ is therefore even, and we may choose signs $s_p\in\{1,-1\}$ on each cycle component so that adjacent vertices receive opposite signs.

\emph{Balanced cycle weights.}
For each $e\in V(D)$, select one of its two cliques $C_i$ and substitute $x_e=t_{i,r_i}-t_{i,r_i-1}$ into $w^Tx$, writing
\[
 w^Tx=\sum_{p\in V(\Gamma)} h_p t_p
\]
with integers $h_p$.
We claim that every cycle component $W$ of $\Gamma$ satisfies
\begin{equation}\label{eq:prefix-weight-balance}
 \sum_{p\in V(W)} s_p h_p=0.
\end{equation}
Indeed, perturbing the prefixes of $\bar x$ by adding $\epsilon s_p$ at each $p\in V(W)$ while fixing all other prefixes preserves all boundary values and all edge sums in~\eqref{eq:prefix-pairs}.
Since $\bar x>0$, all increments remain positive for sufficiently small $|\epsilon|$, so the affine bijection established in the proof of Lemma~\ref{lem:prefix-equations} produces points of $FK(D)$ for both signs of $\epsilon$.
Because $w^Tx$ is constant on $FK(D)$, its variation $\epsilon\sum_{p\in V(W)} s_p h_p$ must vanish, establishing~\eqref{eq:prefix-weight-balance}.

\emph{Elimination along paths.}
For each vertex $p$ of $\Gamma$, initialize its residual weight $g_p$ to $h_p$.
For each edge $a$ of $\Gamma$, initialize its coefficient $\lambda_a$ to zero.
In each path component of $\Gamma$, designate one boundary endpoint as the last vertex.
In each cycle component, delete one edge (leaving its coefficient at $0$) and designate either endpoint of the resulting path as the last vertex.
Starting at the opposite end, remove one leaf at a time until only the designated vertex remains.
When removing a leaf $p$ with incident edge $a=pq$, set $\mu=g_p$ and $\lambda_a=\mu$, and subtract $\mu$ from both $g_p$ and $g_q$.
The residual weight of $p$ is now zero.
With all sums taken over the original graph $\Gamma$, each step preserves the identity
\[
 \sum_{p\in V(\Gamma)}h_p t_p
 =\sum_{a=pq\in E(\Gamma)}\lambda_a(t_p+t_q)
  +\sum_{p\in V(\Gamma)}g_p t_p.
\]
On a path obtained from a cycle $W$, the alternating sum $\sum_{p\in V(W)}s_pg_p$ is initially zero by~\eqref{eq:prefix-weight-balance} and remains zero because $s_p+s_q=0$ at each step.
Thus the last vertex of each such path has final weight zero.
On each original path, any remaining weight lies at a boundary vertex.
All weights and coefficients remain integral, so $\sum_{p\in V(\Gamma)}h_p t_p$ is an integer linear combination of edge sums $t_p+t_q$ and boundary prefixes $t_{i,0},t_{i,d_i}$.
Substituting $t_{i,0}=0$, $t_{i,d_i}=x(C_i)$, and $t_p+t_q=x(N_D^+[e])$ yields integers $a_i,b_e\in\Z$ such that
\begin{equation}\label{eq:prefix-signed-certificate}
 w=\sum_{i\in I}a_i\chi_{C_i}-\sum_{e\in V(D)}b_e\chi_{N_D^+[e]}.
\end{equation}

\emph{Making all multipliers nonnegative.}
Fix $f\in V(D)$.
For $e\ne f$, there is exactly one arc between $e$ and $f$ if $m_{ef}=1$, and a digon if $m_{ef}=2$ by Lemma~\ref{lem:saturation}\ref{item:sat-digon}.
Summing the entries of $\bar x$ over the two indexed cliques containing $f$ (so $\bar x_f$ is counted twice on both sides) gives
\[
 \bar x(N_D^+[f])+\sum_{e:\,f\in N_D^+[e]}\bar x_e
 =\sum_{i:\,f\in C_i}\bar x(C_i)=2.
\]
Since $\bar x(N_D^+[f])=1$, we obtain $\sum_{e:\,f\in N_D^+[e]}\bar x_e=1$ for every $f\in V(D)$.
Because every $f$ lies in two indexed cliques, this reads in vector form as
\[
 \sum_{i\in I}\chi_{C_i}-2\sum_{e\in V(D)}\bar x_e\chi_{N_D^+[e]}=0.
\]
The corresponding combination of right-hand sides is also zero, since $|I|=\sum_{i\in I}\bar x(C_i)=2\sum_{e\in V(D)}\bar x_e$.
Since $\bar x>0$ is rational, clearing denominators gives a strictly positive integer combination of the vectors $\chi_{C_i}$ and $-\chi_{N_D^+[e]}$ summing to $0$.
Adding sufficiently many copies of this identity to~\eqref{eq:prefix-signed-certificate} makes all multipliers nonnegative integers without changing the dual objective value.
\end{proof}

Finally, we handle the inductive step when some coordinate vanishes identically on $FK(D)$.

\begin{lemma}\label{lem:zero-step-tdi}
Let $D$ be a clique-acyclic orientation of a line multigraph.
Suppose $FK(D)$ is nonempty and integral, $x_z=0$ throughout $FK(D)$, and $\sigma(D-z)$ is TDI.
Then $\sigma(D)$ is TDI.
\end{lemma}
\begin{proof}
Set $Q=FK(D-z)$ and $c=\chi_{N_D^+(z)}$.
Eliminating column $z$ from $\sigma(D)$ while retaining all rows gives the system $\sigma(D-z)$ augmented by the single inequality $c^Tx\ge 1$, together with duplicate clique rows and trivial constant inequalities ($0\le 0$ and $0\le 1$); discarding duplicates and constant rows leaves TDI unchanged (note that $0\le 1$ cannot appear with positive weight in any optimal dual).
Call the reduced system $\widehat\sigma$.
Its feasible set $P=Q\cap\{c^Tx\ge 1\}$ is nonempty and integral, and $Q$ is integral since $\sigma(D-z)$ is TDI.
In particular, $\max_Q c^Tx\ge 1$.

\emph{Case 1: $\max_Q c^Tx>1$.}
Taking a convex combination of a point in $Q$ with $c^Tx>1$ and a point in the relative interior of $Q$ (with a sufficiently small positive weight on the latter) yields a relative-interior point of $Q$ satisfying $c^Tx>1$.
A small relative neighborhood of this point lies in $P$, so $P$ and $Q$ have the same affine hull.
Every $w\in\Z^{V(D)\setminus\{z\}}$ constant on $P$ is therefore constant on $Q$.
Because $\sigma(D-z)$ is TDI, complementary slackness at a relative-interior point of $Q$ writes $w$ as a nonnegative integer combination of rows of $\sigma(D-z)$ globally tight on $Q$ (and hence globally tight on $P$).
Every vertex of $P$ is the projection of a kernel incidence vector of $D$.
Thus all rows of $\widehat\sigma$ have slack $0$ or $1$ at every vertex of $P$, including the retained row since $c^Tx\in\{1,2\}$ by~\eqref{eq:neighborhood-cover} and domination at $z$.
Lemma~\ref{lem:binary-slack} now implies that $\widehat\sigma$ is TDI.

\emph{Case 2: $\max_Q c^Tx=1$.}
Here $P$ is the exposed face $Q\cap\{c^Tx=1\}$.
Given an integral objective $w$ on $P$, since $Q$ has finitely many vertices we can pick an integer $M\ge 0$ large enough that every maximizer of $w+Mc$ over $Q$ lies in $P$.
Taking an integral optimal dual for $w+Mc$ in $\sigma(D-z)$ together with multiplier $M$ on the retained inequality $-c^Tx\le -1$ gives an integral optimal dual for $w$ in $\widehat\sigma$, of value $\max_Q(w+Mc)^Tx-M=\max_P w^Tx$.
Thus $\widehat\sigma$ is again TDI.

In both cases, restoring the discarded duplicate and constant rows and applying Lemma~\ref{lem:zero-lift} to reinsert column $z$ shows that $\sigma(D)$ is TDI.
\end{proof}

\begin{proof}[Proof of Theorem~\ref{thm:general-characterization}: dual equivalence]
By the Edmonds--Giles theorem, \ref{item:gen-km} implies \ref{item:gen-ki}.
For the converse, induct on $|V(D)|$ for a KI clique-acyclic orientation $D$.
The empty digraph is immediate.
Every proper induced subdigraph of $D$ is KI and hence KM by the induction hypothesis, so it remains to prove that $\sigma(D)$ is TDI.

By Lemma~\ref{lem:fk-nonempty}, $FK(D)\ne\varnothing$.
If some coordinate $x_z$ vanishes throughout $FK(D)$, then $\sigma(D-z)$ is TDI by induction, and Lemma~\ref{lem:zero-step-tdi} gives TDI of $\sigma(D)$.
Otherwise, averaging feasible points produces a strictly positive vector in $FK(D)$, while nonemptiness and integrality provide a kernel of $D$.
Combining Lemmas~\ref{lem:prefix-lattice} and~\ref{lem:binary-slack} (merging coefficients whenever two indexed cliques in $\mathcal C$ coincide as vertex subsets of $D$) shows that $\sigma(D)$ is TDI.
Thus $D$ is KM.
\end{proof}

\section{Consequences for stable matchings in multigraphs}
\label{sec:stable-consequences}

Fix a preference system $(H,\prec)$ on a loopless multigraph.
We characterize SMI and SMM by the way preferences along disjoint cycles interact with the edges outside them.
As shown in Section~\ref{sec:line-ca}, a cyclic preference triangle already rules out both SMI and SMM.
We therefore treat such triangles separately.

A \emph{preference cycle} in $(H,\prec)$ is a root cycle of length $2$ or at least $4$ whose edges can be ordered as $e_1,\ldots,e_k$ so that, writing $v_i$ for the vertex between $e_i$ and $e_{i+1}$ along the cycle (indices modulo $k$, with $v_1,v_2$ the two endpoints when $k=2$),
\[
 e_{i+1}\prec_{v_i} e_i \qquad(i=1,\ldots,k).
\]
Thus each vertex prefers the next edge of the traversal to the preceding one.
For a parallel pair ($k=2$), the two endpoints prefer different copies.
A \emph{preference-cycle packing} is a vertex-disjoint union of preference cycles, identified with its edge set $S\subseteq E(H)$ (the empty packing is allowed).

For a packing $S$, the set of outside edges with exactly two dominators in $S$ is
\[
 T_\prec(S)=\{z\in E(H)\setminus S:|\varphi_\prec(z)\cap S|=2\}.
\]
Let $B_\prec(S)$ be the simple undirected graph on vertex set $S$ obtained by joining consecutive edges along each preference cycle in $S$ (so a parallel $2$-cycle gives a single edge) and joining the two edges of $\varphi_\prec(z)\cap S$ for each $z\in T_\prec(S)$, suppressing parallel edges.

For $F=S\cup T_\prec(S)$, the graph $B_\prec(S)$ is bipartite if and only if $S$ can be partitioned into two stable matchings of $(H_F,\prec_F)$.
Indeed, in a proper $2$-coloring of $B_\prec(S)$ the two edges of $S$ at each covered vertex have opposite colors, so each color class is a matching.
For $e\in S$, both $e$ and its successor on the preference cycle belong to $\varphi_{\prec_F}(e)$ and have opposite colors.
For $z\in T_\prec(S)$, its two dominators in $S$ also have opposite colors.
Thus both matchings are stable on $F$.
Conversely, if two stable matchings on $F$ partition $S$, the matching condition separates consecutive edges, and stability at each $z\in T_\prec(S)$ separates its two dominators in $S$.
This equivalence holds even in the presence of cyclic preference triangles.

\begin{theorem}\label{thm:stable-hereditary}
Let $(H,\prec)$ be a preference system.
The following are equivalent:
\begin{enumerate}
\item\label{item:stable-smi} $(H,\prec)$ is stable-matching ideal;
\item\label{item:stable-smm} $(H,\prec)$ is stable-matching Mengerian;
\item\label{item:stable-bip} $(H,\prec)$ contains no cyclic preference triangle and $B_\prec(S)$ is bipartite for every preference-cycle packing $S\subseteq E(H)$;
\item\label{item:stable-part} $(H,\prec)$ contains no cyclic preference triangle and, for every preference-cycle packing $S\subseteq E(H)$, the edge set $S$ partitions into two stable matchings of $(H_{S\cup T_\prec(S)},\prec_{S\cup T_\prec(S)})$.
\end{enumerate}
\end{theorem}
\begin{proof}
If $(H,\prec)$ contains a cyclic preference triangle, the restriction to its three edges has the unique feasible point $(1/2,1/2,1/2)$ in the Rothblum system (Section~\ref{sec:line-ca}).
Thus \ref{item:stable-smi} fails, and \ref{item:stable-smm} fails by the Edmonds--Giles theorem. Conditions \ref{item:stable-bip} and \ref{item:stable-part} also fail.
This point violates the clique inequality of the induced directed triangle, so the two fractional polytopes differ on this restriction.

Suppose henceforth that there is no cyclic preference triangle.
Then $D_\prec$ is CA by Lemma~\ref{lem:preference-ca}.
For $F\subseteq E(H)$, the orientation $D_\prec[F]=D_{\prec_F}$ has closed out-neighborhoods $\varphi_{\prec_F}(e)=\varphi_\prec(e)\cap F$ for $e\in F$.
With the nonempty stars of $H_F$ as indexed cliques, system~\eqref{eq:direct} coincides with the Rothblum system~\eqref{eq:rothblum} on $(H_F,\prec_F)$ apart from rows $0\le 1$ at isolated vertices.
Lemma~\ref{lem:redundant} therefore gives, for each $F$,
\[
 FK(D_\prec[F])=FSM(H_F,\prec_F),
 \qquad
 \sigma(D_\prec[F])\text{ is TDI}\ \Longleftrightarrow\
 \pi(H_F,\prec_F)\text{ is TDI}.
\]
Hence \ref{item:stable-smi} and \ref{item:stable-smm} are equivalent to KI and KM of $D_\prec$, respectively.

We next identify the two kinds of cycle packings.
A preference cycle of length two induces a digon in $D_\prec$, and one of length at least four induces a directed cycle because nonconsecutive edges are disjoint.
Vertex-disjoint preference cycles yield components with no arcs between them.
Conversely, a digon requires two parallel edges preferred in opposite orders at their endpoints.
Any other component of an induced directed-cycle packing in $D_\prec$ is a directed cycle $e_1\to\cdots\to e_k\to e_1$ with $k\ge 4$ by CA.
Consecutive root edges $e_i,e_{i+1}$ share exactly one endpoint $v_i$, since if they were parallel then $e_{i-1}$ would also meet $e_{i+1}$, giving a chord.
The $v_i$ are distinct, since a repetition would make two nonconsecutive edges meet.
Thus $e_i=v_{i-1}v_i$ and $e_{i+1}\prec_{v_i} e_i$ for each $i$ modulo $k$.
Different components use disjoint root vertices, as required.

For each such packing $S$ and each $z\notin S$, we have $\varphi_\prec(z)\cap S=N_{D_\prec}^+(z)\cap S$.
It follows that $T_\prec(S)=T_{D_\prec}(S)$ and $B_\prec(S)=B_{D_\prec}(S)$.
Theorem~\ref{thm:general-characterization} now gives the equivalence of \ref{item:stable-smi}--\ref{item:stable-bip}, and the coloring argument above proves \ref{item:stable-bip}$\Leftrightarrow$\ref{item:stable-part}.
\end{proof}

A bipartition of $H$ induces a proper $2$-coloring of every auxiliary graph $B_\prec(S)$.
Theorem~\ref{thm:stable-hereditary} thus extends the integrality theorem of Rothblum~\cite{Roth92} and the TDI theorem of Kir\'aly and Pap~\cite{KiraPap08} to bipartite multigraphs with arbitrary strict orders on parallel edges.

\begin{corollary}\label{cor:stable-bipartite}
Let $(H,\prec)$ be a preference system on a bipartite multigraph $H$.
Then $(H,\prec)$ is stable-matching ideal and stable-matching Mengerian; in particular, $FSM(H,\prec)$ is integral and $\pi(H,\prec)$ is TDI.
\end{corollary}
\begin{proof}
Fix a bipartition $b:V(H)\to\{0,1\}$.
Since $H$ is triangle-free, $(H,\prec)$ has no cyclic preference triangle.
We verify condition~\ref{item:stable-bip} of Theorem~\ref{thm:stable-hereditary}.

Let $S\subseteq E(H)$ be a preference-cycle packing.
For each vertex $v\in V(H)$ covered by $S$, let $h(v)$ be the preferred of the two edges of $S$ incident with $v$.
Because preferences cycle around each component of $S$ (including parallel $2$-cycles), every edge $e\in S$ equals $h(v)$ at exactly one of its endpoints $v$; set $c(e)=b(v)$.
At each covered vertex $v$, one incident edge of $S$ is $h(v)$ and the other is selected at its opposite endpoint in the bipartition, so consecutive edges on every cycle of $S$ receive opposite colors.

Now take $z=uv\in T_\prec(S)$ with $\varphi_\prec(z)\cap S=\{e,f\}$.
If $e$ and $f$ share an endpoint of $z$, they are the two cycle edges at that vertex and have opposite colors.
Otherwise, up to exchanging $e$ and $f$, only $e$ meets $u$ and only $f$ meets $v$ among the two dominators.
At $u$, exactly one edge of $S$ is preferred to $z$, so $e=h(u)$. Similarly $f=h(v)$, giving $c(e)=b(u)\ne b(v)=c(f)$.
Thus $c$ properly $2$-colors $B_\prec(S)$ for every $S$, and Theorem~\ref{thm:stable-hereditary} completes the proof.
\end{proof}

\section{Recognition complexity}
\label{sec:recognition}

For stable-matching recognition the input is a preference system $(H,\prec)$.
For kernel recognition the input is an orientation $D$ of a line multigraph together with a representation as $L(H)$.

By Theorem~\ref{thm:stable-hereditary}\ref{item:stable-bip}, failure of SMI or SMM is certified by a cyclic preference triangle or a preference-cycle packing $S$ with nonbipartite $B_\prec(S)$.
For CA orientations, Theorem~\ref{thm:general-characterization}\ref{item:gen-bip} gives an induced directed-cycle packing $S$ with nonbipartite $B_D(S)$ as a certificate of failure of KI or KM.
We can check the triangle or packing directly. Given $S$, we scan the preference lists for pairs of dominators or the arcs for pairs of out-neighbors in $S$, construct the corresponding auxiliary graph, and test bipartiteness.
All these checks take polynomial time, as does testing CA on the family of cliques described in Remark~\ref{rem:clique-family}.
Hence all four recognition problems belong to coNP.

\begin{theorem}\label{thm:recognition-complexity}
The following recognition problems are coNP-complete:
\begin{enumerate}
\item\label{item:rec-stable} deciding whether a preference system $(H,\prec)$ is SMI, or equivalently SMM;
\item\label{item:rec-kernel} deciding whether a clique-acyclic orientation $D$ of a line multigraph is KI, or equivalently KM.
\end{enumerate}
Hardness persists on simple triangle-free root graphs, even under the promise that every edge restriction admits a stable matching in~\ref{item:rec-stable}, or that $D$ is kernel perfect in~\ref{item:rec-kernel}.
\end{theorem}
\begin{proof}
We reduce the directed two-disjoint-paths problem, which is NP-complete~\cite{FortHopWyl80}, to deciding whether a preference system is \emph{not} SMI.
Given a digraph $G_0$ and four distinct terminals $s_1,t_1,s_2,t_2$, we construct a preference system $(H,\prec)$ on a simple triangle-free root such that
\begin{align*}
 &\text{$G_0$ has vertex-disjoint directed $s_1$--$t_1$ and $s_2$--$t_2$ paths}\\
 &\quad\Longleftrightarrow\quad
 \text{$B_\prec(S)$ is nonbipartite for some preference-cycle packing $S$ in $H$.}
\end{align*}
Since $H$ is triangle-free, Theorem~\ref{thm:stable-hereditary}\ref{item:stable-bip} identifies the latter condition with failure of SMI.

Discard loops and repeated arcs of $G_0$. Form $G$ by adding two vertices $u,v$ and the paths $t_1\to u\to s_2$ and $t_2\to v\to s_1$. Set $a=(t_2,v)$.
Any solution in $G_0$, together with the four new arcs, forms a directed simple cycle through $u$ and $a$.
Conversely, every such cycle uses all four new arcs since $u$ and $v$ each have indegree and outdegree one. Deleting $u$ and $v$ recovers the required vertex-disjoint paths.

\emph{Construction.}
For each arc $b=(w,w')\in A(G)$, introduce a midpoint vertex $m_b$ and two root edges $\ell_b=wm_b$ and $r_b=m_bw'$.
The resulting \emph{core} $H_0$ is simple and bipartite, with bipartition classes $V(G)$ and $\{m_b:b\in A(G)\}$.
At each $w\in V(G)$, rank all edges $\ell_b$ for arcs $b$ leaving $w$ ahead of all edges $r_b$ for arcs entering $w$, with arbitrary orders within the two blocks.
At each midpoint $m_b$, set $r_b\prec_{m_b}\ell_b$.
Thus a preference cycle in $H_0$ traverses each subdivided arc in its direction in $G$.
Conversely, the subdivision of every directed simple cycle of $G$ is an even preference cycle alternating between $\ell$-edges and $r$-edges.

Since $u$ and $m_a$ lie in opposite bipartition classes of $H_0$, any preference cycle through both splits into two $u$--$m_a$ paths of odd length.
To produce an odd cycle in the auxiliary graph, we join $u$ and $m_a$ by an even path and attach private cycles that allow a packing to cover its internal vertices.

Let $P$ be the $4$-edge path with new internal vertices $x,y,z$ and edges
\[
 p=ux,\qquad e=xy,\qquad f=yz,\qquad q=zm_a.
\]
Attach to each $w\in\{x,y,z\}$ a private $4$-cycle $Q_w$ meeting the rest of $H$ only at $w$.
Equip each $Q_w$ with cyclic preferences, writing $i_w$ and $o_w$ for its incoming and outgoing edges at $w$ in the clockwise traversal shown in Figure~\ref{fig:recognition-reduction}(a).
Set the preference lists at $x,y,z$ (from most to least preferred) to
\[
 \begin{array}{ll}
 x:& o_x\prec_x e\prec_x p\prec_x i_x,\\
 y:& o_y\prec_y f\prec_y e\prec_y i_y,\\
 z:& o_z\prec_z f\prec_z q\prec_z i_z.
 \end{array}
\]
At $u$, insert $p$ strictly between the two core blocks, and at $m_a$, set $r_a\prec_{m_a}q\prec_{m_a}\ell_a$.
At every other vertex of each $Q_w$, prefer the next edge in the clockwise traversal to the preceding one.
The resulting simple graph $H$ has $|V(G)|+|A(G)|+12$ vertices and $2|A(G)|+16$ edges, and is constructed in polynomial time.

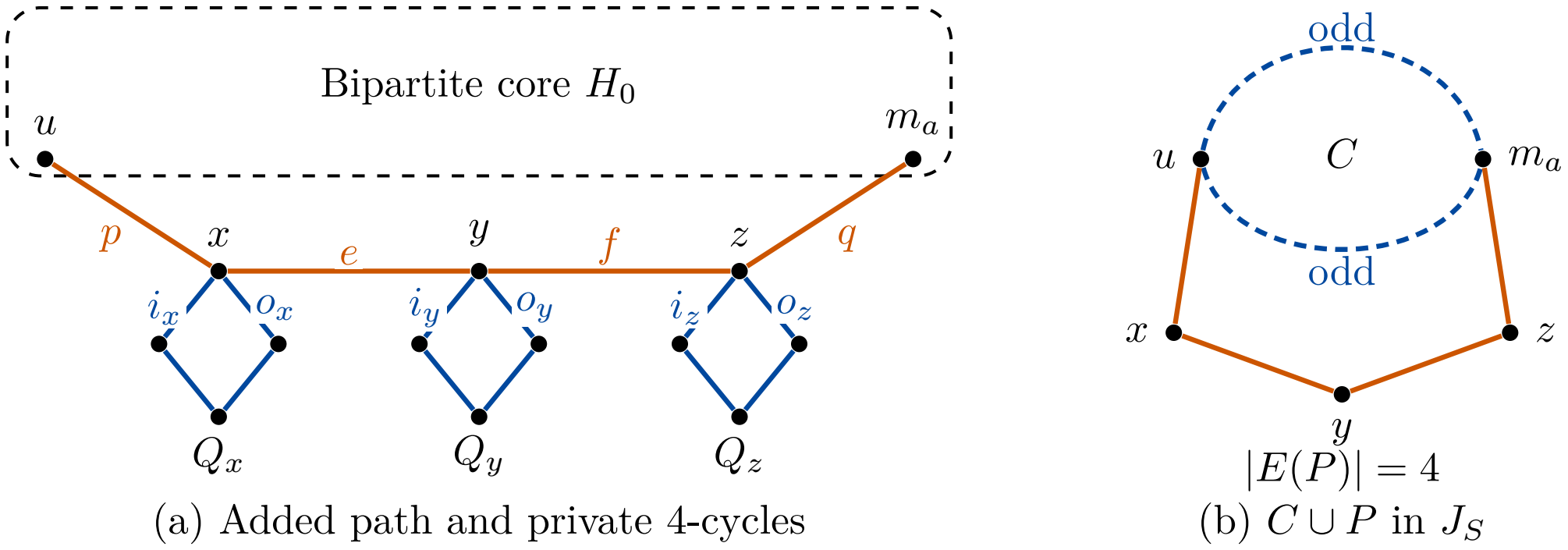
\begin{figure}[t]
\centering
\begin{tikzpicture}[fig base,x=0.92cm,y=0.95cm]
\path[region box]
 (-0.35,0.85) rectangle (8.35,2.35);
\node at (4,1.65) {Bipartite core $H_0$};
\node[root vertex,label=above:$u$] (u) at (0,1) {};
\node[root vertex,label=above:$m_a$] (ma) at (8,1) {};
\node[root vertex,label=above:$x$] (x) at (1.6,0) {};
\node[root vertex,label=above:$y$] (y) at (4,0) {};
\node[root vertex,label=above:$z$] (z) at (6.4,0) {};
\draw[accent edge] (u) -- node[below left=1pt,edge label] {$p$} (x);
\draw[accent edge] (x) -- node[above,edge label] {$e$} (y);
\draw[accent edge] (y) -- node[above,edge label] {$f$} (z);
\draw[accent edge] (z) -- node[below right=1pt,edge label] {$q$} (ma);
\foreach \v/\xc in {x/1.6,y/4,z/6.4}{
 \node[root vertex] (\v-l) at (\xc-0.55,-0.65) {};
 \node[root vertex] (\v-b) at (\xc,-1.3) {};
 \node[root vertex] (\v-r) at (\xc+0.55,-0.65) {};
 \draw[primary edge] (\v) -- node[right,edge label] {$o_{\v}$} (\v-r);
 \draw[primary edge] (\v-r) -- (\v-b);
 \draw[primary edge] (\v-b) -- (\v-l);
 \draw[primary edge] (\v-l) -- node[left,edge label] {$i_{\v}$} (\v);
 \node at (\xc,-1.65) {$Q_{\v}$};
}
\node at (4,-2.25) {(a) Added path and private $4$-cycles};
\begin{scope}[xshift=9.8cm]
\node[root vertex,label=left:$u$] (cu) at (0,1) {};
\node[root vertex,label=right:$m_a$] (cm) at (2.6,1) {};
\draw[primary dashed]
 (cu) .. controls (0.3,2.3) and (2.3,2.3) ..
 node[above,edge label] {odd} (cm);
\draw[primary dashed]
 (cu) .. controls (0.3,-0.05) and (2.3,-0.05) ..
 node[below,edge label] {odd} (cm);
\node at (1.3,1.05) {$C$};
\node[root vertex,label=left:$x$] (cx) at (-0.25,-0.55) {};
\node[root vertex,label=below:$y$] (cy) at (1.3,-1.1) {};
\node[root vertex,label=right:$z$] (cz) at (2.85,-0.55) {};
\draw[accent edge] (cu) -- (cx) -- (cy) -- (cz) -- (cm);
\node at (1.3,-1.78) {$|E(P)|=4$};
\node at (1.3,-2.25) {(b) $C\cup P$ in $J_S$};
\end{scope}
\end{tikzpicture}
\caption{The reduction in Theorem~\ref{thm:recognition-complexity}.
(a) The orange path $P$ joins $u$ and $m_a$ in opposite classes of the bipartite core $H_0$. Preferences on each private $4$-cycle run clockwise.
(b) For the packing $S$ formed by $Q_x,Q_y,Q_z$ and a core cycle $C$ through $u$ and $m_a$, the drawing shows $C\cup P$ in the graph $J_S$ on the covered root vertices.
Either path along $C$ from $u$ to $m_a$ forms an odd cycle with $P$, which the isomorphism $h$ carries to $B_\prec(S)$.}
\label{fig:recognition-reduction}
\end{figure}

\emph{Preference cycles and the existence promise.}
In each private $4$-cycle $Q_w$, only $w$ is incident with an edge outside $Q_w$.
Hence any simple root cycle using an edge of $Q_w$ must be $Q_w$ itself.
Any simple cycle using an edge of $P$ must therefore traverse all of $P$ and return through the core.
Neither traversal of $P$ respects the cyclic preferences. The order $p,e,f,q$ fails at $z$ because $f\prec_z q$, and the order $q,f,e,p$ fails at $y$ because $f\prec_y e$.
Thus the preference cycles are precisely the subdivisions of directed simple cycles of $G$ and the three private $4$-cycles, all of which are even.

The same description of simple cycles shows that $H$ is triangle-free.
Hence $D_\prec$ is CA by Lemma~\ref{lem:preference-ca}. Since there are no odd preference cycles, Theorem~\ref{thm:bkw} implies that $D_\prec$ is kernel perfect.
Equivalently, every edge restriction of $(H,\prec)$ admits a stable matching.

\emph{The auxiliary graph on covered root vertices.}
Fix a preference-cycle packing $S$ and let $U$ be the set of vertices it covers.
As in the proof of Corollary~\ref{cor:stable-bipartite}, let $h(w)$ be the preferred of the two edges of $S$ at $w\in U$.
Each edge of $S$ is preferred at exactly one endpoint, so $h$ is a bijection from $U$ to $S$.
We claim that $h$ gives an isomorphism
\[
 J_S=(U,S\cup P_S)\ \cong\ B_\prec(S),
 \qquad P_S=\{rs\in E(P):r,s\in U\}.
\]
Indeed, for every $rs\in S$ the pair $h(r),h(s)$ is consecutive on its preference cycle, and all consecutive pairs arise this way.
Consider an edge in $T_\prec(S)$. If its two dominators in $S$ are incident with the same endpoint, they already form such a pair.
A new pair therefore requires both endpoints to be covered by $S$.
Every edge of $H_0$ outside $S$ has an uncovered midpoint, since a preference cycle through $m_b$ must use both $\ell_b$ and $r_b$ even when $b=a$.
Likewise, every edge of $Q_w$ outside $S$ has an uncovered endpoint distinct from $w$.
Thus only edges of $P$ can contribute new pairs.
At each covered endpoint $w$ of a path edge, the preference list places that edge strictly between the two incident edges of $S$.
Hence $rs\in E(P)$ has exactly two dominators in $S$ if and only if $r,s\in U$, in which case they are $h(r)$ and $h(s)$.
This proves the claimed isomorphism.

\emph{Correctness of the reduction.}
If $G$ has a directed simple cycle through $u$ and $a$, take $S$ to consist of its subdivision $C$ and the three private $4$-cycles.
Then $P_S=E(P)$. Since $u$ and $m_a$ lie in opposite classes of $H_0$, either path between them along $C$ has odd length.
Together with the four edges of $P$ it forms an odd cycle in $J_S$ (Figure~\ref{fig:recognition-reduction}(b)), so $B_\prec(S)$ is nonbipartite.

Conversely, suppose $B_\prec(S)$ is nonbipartite and take an odd cycle in $J_S$.
All cycles of $S$ are even, so this odd cycle uses an edge of $P_S$.
As a simple cycle of $H$, it must traverse all of $P$ and return from $m_a$ to $u$ along core edges of $S$.
The core cycles of $S$ are vertex-disjoint, so one of them contains both $u$ and $m_a$.
It uses both $\ell_a$ and $r_a$ and projects to a directed simple cycle of $G$ through $u$ and $a$, as required.

This establishes coNP-hardness of recognizing SMI and SMM, completing~\ref{item:rec-stable}.
For~\ref{item:rec-kernel}, we construct in polynomial time the kernel-perfect CA orientation $D_\prec$ of the line graph of the simple triangle-free root $H$.
The equivalences on all edge restrictions proved in Theorem~\ref{thm:stable-hereditary} identify SMI and SMM of $(H,\prec)$ with KI and KM of $D_\prec$, respectively, so the same reduction establishes~\ref{item:rec-kernel}.
\end{proof}

Hardness persists when we drop the CA assumption.
Theorem~\ref{thm:general-characterization} no longer applies, so we use a polynomial-size subsystem of $\sigma(D)$ to prove membership in coNP.

\begin{corollary}\label{cor:recognition-general}
Recognizing kernel ideal orientations and recognizing kernel Mengerian orientations of line multigraphs (without assuming clique-acyclicity) are both coNP-complete.
\end{corollary}
\begin{proof}
Hardness follows from Theorem~\ref{thm:recognition-complexity}\ref{item:rec-kernel}, whose constructed orientations are all CA.
For coNP membership, let $D$ be an orientation of $L(H)$ and write $D'=D[F]$ for an induced subdigraph, where $F\subseteq V(D)=E(H)$.
In the representation $L(H_F)$ of its underlying line multigraph, take the nonempty stars and the nonempty sets of all edges on three root vertices.
Retain their distinct capacity rows together with all nonnegativity and domination rows to form a polynomial-size subsystem $\widehat\sigma(D')$ of $\sigma(D')$.
By Remark~\ref{rem:clique-family}, $\widehat\sigma(D')$ defines $FK(D')$.

Every omitted clique $Q$ of $D'$ lies in a retained clique $C$, and its inequality satisfies $\chi_Q=\chi_C+\sum_{e\in C\setminus Q}(-\chi_e)$ with right-hand side $1$.
Substituting these nonnegative integer combinations in an integral optimal dual of $\sigma(D')$ preserves the objective vector and dual value, while any integral optimal dual of $\widehat\sigma(D')$ extends by zeros to $\sigma(D')$; if $FK(D')=\varnothing$, both systems are vacuously TDI.
Hence $\widehat\sigma(D')$ is TDI if and only if $\sigma(D')$ is TDI.

A failure of KI is certified by an induced subdigraph $D'=D[F]$ and a nonintegral vertex $x$ of $FK(D')$.
With $n=|F|$, such a vertex is uniquely determined by $n$ linearly independent tight rows of $\widehat\sigma(D')$.
All coefficients and right-hand sides belong to $\{0,\pm1\}$, so Hadamard's inequality bounds the absolute value of each determinant in Cramer's rule by $n^{n/2}$.
Thus $x$ has polynomial encoding length, and we can verify nonintegrality, feasibility, and full rank of the tight rows in polynomial time.
For KM, Cook, Lov\'asz, and Schrijver~\cite{CookLovSchr84} proved that testing TDI of a rational linear system with an integral constraint matrix lies in coNP.
Because $\widehat\sigma(D')$ has an integral constraint matrix, specifying $V(D')$ together with a non-TDI certificate for $\widehat\sigma(D')$ places KM recognition in coNP.
\end{proof}

\section*{Acknowledgments}
Part of this work was done during the author's Ph.D.\ studies at the University of Hong Kong, and the author is grateful to Prof.\ Wenan Zang for proposing the problem and for discussions during its early stages.
The remaining gaps in the proof were closed with the assistance of GPT-6 Astra, which provided key ideas and arguments.
The author has verified all proofs and takes full responsibility for their correctness and all other content of this paper.

\bibliographystyle{abbrv}

\end{document}